\documentclass[a4paper,12pt,twoside,reqno]{amsart}

\usepackage[T1]{fontenc}
\usepackage[utf8]{inputenc}
\usepackage[english]{babel}

\usepackage[osf]{mathpazo}
\usepackage{eucal}
\usepackage{mathrsfs}
\usepackage{microtype}

\usepackage{amsmath,amssymb,amsthm}
\usepackage{mathtools}
\usepackage{esint}
\usepackage{upgreek}

\usepackage{graphicx}
\usepackage{array}
\usepackage{enumitem}
\usepackage{xcolor}
\usepackage{setspace}
\usepackage{tikz}
\usepackage{tikz-cd}
\usepackage{hyperref}
\usepackage{xfrac}
\allowdisplaybreaks

\makeatletter
\@ifundefined{CMcal}{\DeclareMathAlphabet{\CMcal}{OMS}{cmsy}{m}{n}}{}
\makeatother

\theoremstyle{plain}
\newtheorem{theorem}{Theorem}[section]

\newtheorem{proposition}[theorem]{Proposition}
\newtheorem{lemma}[theorem]{Lemma}

\theoremstyle{definition}
\newtheorem{definition}[theorem]{Definition}

\theoremstyle{remark}
\newtheorem{remark}[theorem]{Remark}
\newtheorem{example}[theorem]{Example}

\numberwithin{equation}{section}
\numberwithin{figure}{section}
\numberwithin{table}{section}

\newcommand{\R}{\mathbb{R}}
\newcommand{\N}{\mathbb{N}}
\newcommand{\C}{\mathbb{C}}

\newcommand{\Z}{\mathbb{Z}}

\newcommand{\s}[1]{\CMcal{#1}}

\newcommand{\bb}[1]{\mathscr{#1}}

\newcommand{\bra}[1]{\langle#1|}
\newcommand{\ket}[1]{|#1\rangle}

\newcommand{\expo}[1]{\,\mathrm{e}^{#1}\,}

\newcommand{\ii}{\mathrm{i}}

\newcommand{\ie}{\textsl{i.\,e.\,}}

\DeclareMathOperator{\Ad}{Ad}

\hypersetup{
  colorlinks=true,
  linkcolor=purple,
  citecolor=teal,
  urlcolor=blue,
  filecolor=magenta,
  breaklinks=true,
  bookmarksopen=true,
  pdftitle={Fr\'echet structure over AF algebras II},
  pdfauthor={Giuseppe De Nittis, Juli\'an G\'omez},
}

\begin{document}

\title[Fr\'echet structure over AF algebras II]{
Fr\'echet structure over AF algebras II}

\author[G. De~Nittis]{Giuseppe De Nittis}

\author[J. G\'omez]{Juli\'an G\'omez}

\address[G. De~Nittis]{Facultad de Matem\'aticas \& Instituto de F\'isica,
  Pontificia Universidad Cat\'olica de Chile, Santiago, Chile.}
\email{gidenittis@uc.cl}

\address[J. G\'omez]{Departamento de Matem\'aticas,
  Universidad de los Andes, Bogot\'a, Colombia \&
  Facultad de Matem\'aticas,
  Pontificia Universidad Cat\'olica de Chile, Santiago, Chile.}
\email{jd.calderon@uniandes.edu.co}

\date{\today}
.
.

\begin{abstract}
This is the second of two papers devoted to Fréchet structures on approximately finite-dimensional (AF) $C^*$-algebras and their derivations. We consider AF algebras whose finite-dimensional approximating subalgebras are attached to the points of a discrete metric space in a way compatible with its geometry, and we associate with them a Fréchet algebra of almost-local elements. This framework includes the algebra of compact operators studied in the first paper, quantum spin systems and certain graph $C^*$-algebras. We then study derivations defined by spatially distributed families of almost-local elements, the so-called $0$-chains, and establish sufficient conditions for their Fréchet continuity, allowing polynomial spatial growth subject to a suitable relation between the growth exponents and the localization norms. Since continuity alone does not guarantee the existence of a dynamics, we introduce an additional condition on the spatial propagation of the corresponding finite-volume dynamics. Under these assumptions, we prove that the derivation generates a unique one-parameter group of automorphisms of the Fréchet algebra, strongly continuous in its topology, which extends to a strongly continuous dynamics on the underlying $C^*$-algebra. We illustrate this result with examples from quantum spin systems, including one whose dynamics does not satisfy Lieb--Robinson bounds.
\end{abstract}

\maketitle
\tableofcontents

\section{Introduction}\label{sec:Intr0}

In statistical mechanics, particularly in the study of quantum many-body systems, the dynamics of a system is typically described in terms of interactions between its local degrees of freedom. While these interactions give rise to well-defined dynamics within finite regions of the system, establishing the existence of a global dynamics in the thermodynamic limit is a considerably harder problem. Within the algebraic formulation of quantum statistical mechanics, this amounts to studying whether the generally unbounded derivations associated with such interactions generate strongly continuous one-parameter groups of automorphisms of the algebra of observables.

 \smallskip

Closely related to this problem is the question of how the dynamics affects the localization properties of observables. Indeed, an observable initially localized within a finite region of the system need not remain strictly localized under time evolution. The geometry of the underlying lattice provides a natural means of quantifying this propagation. In quantum spin systems, Lieb--Robinson bounds play a fundamental role in controlling such propagation and, at the same time, in establishing the existence of the dynamics in the thermodynamic limit (see, for instance,~\cite{Nachtergaele-Sims-Young-Quasilocality-bounds}).

 \smallskip

A natural algebraic setting in which to study these localization properties is provided by the Fréchet algebra of almost-local observables, consisting of those observables that can be rapidly approximated by local ones. Originally introduced in the context of algebraic quantum field theory~\cite{araki1967collision}, these algebras were subsequently adapted to the study of quantum spin systems~\cite{bachmann2016lieb,Kapustin-Sopenko-Local-Noether}. The relationship between the Lieb--Robinson condition and continuity with respect to the topology of this Fréchet algebra was investigated in~\cite{JulianLiebRobinson}, where it was shown, in particular, that Fréchet-continuous automorphisms need not satisfy the Lieb--Robinson condition.

 \smallskip

From a more mathematical perspective, the construction of the Fréchet algebra of almost-local observables relies on a particular feature of quantum spin algebras: their approximately finite-dimensional structure is intrinsically related to the geometry of the underlying lattice. A similar connection between the geometry of a discrete metric space and the inductive structure of an approximately finite-dimensional (AF) algebra was considered in the first paper of this series~\cite{PartI}, in the context of compact operators.

 \smallskip

Motivated by these observations, in the present work we develop a general framework for AF algebras endowed with a spatial structure over a discrete metric space $(X,d)$. More precisely, we consider AF algebras $\bb{A}$ equipped, at each point $x \in X$, with an increasing family of finite-dimensional subalgebras
$$ \{\bb{A}_r^x\}_{r \in \N_0} \; ,$$
whose mutual relations reflect the geometry of the underlying metric space. By considering elements of $\bb{A}$ that can be rapidly approximated by elements of these local subalgebras, and equipping the resulting space with the family of norms
\begin{equation*}
    \|A\|_{\mathfrak{G}^x, \alpha} \; := \; \|A\| + \sup_{r \in \N_0}(1 + r)^\alpha \inf_{B \in \bb{A}_r^x}\|A - B\| \; , \qquad \alpha \in \N_0 \; ,
\end{equation*}
we construct a corresponding Fréchet $*$-algebra $\bb{A}_\infty$ of almost-local elements. Both this algebra and its Fréchet topology are independent of the choice of the reference point $x \in X$.

 \smallskip

The construction of these spatial Fréchet algebras, together with the study of their basic properties, is presented in Sections~\ref{Section: Spatial Frechet Structures} and~\ref{Section: Spatial Frechet algebras over X}. In particular, in Section~\ref{Section: Spatial Frechet algebras over X} we illustrate this construction in the context of compact operators, which recovers the setting of~\cite{PartI}, quantum spin algebras and graph $C^*$-algebras associated with suitable acyclic graphs.

 \smallskip

Within this general framework, we study derivations arising from spatially distributed families of almost-local elements. To this end, we adopt the formalism of $0$-chains introduced in the context of quantum spin systems~\cite{Kapustin-Sopenko-Local-Noether} and subsequently considered in the setting of compact operators in the first paper of this series. Given a $0$-chain
$$ \Phi: X \longrightarrow \bb{A}_\infty \; ,$$
we associate with it the formal derivation
$$ \delta_\Phi(A) \; := \;  \ii \sum_{x \in X}[\Phi(x), A] \; .$$
A first question is under which conditions on $\Phi$ this expression is well-defined. At the very least, one would like $\delta_\Phi$ to be defined on the subalgebra of local elements, thereby obtaining a densely defined derivation on $\bb{A}$. In the context of quantum spin systems, this problem is discussed in~\cite[Section 6.2]{Bratteli-Robinson-2}, where derivations are described in terms of \emph{interactions} rather than $0$-chains.

 \smallskip

From the perspective of the present work, however, we are interested in whether $\delta_\Phi$ is defined on the entire Fréchet algebra $\bb{A}_\infty$ and, moreover, whether it acts continuously on it. In the context of quantum spin algebras, Kapustin and Sopenko~\cite{Kapustin-Sopenko-Local-Noether} show that this is indeed the case for $0$-chains satisfying the uniformity conditions
$$ \sup_{x \in X}\|\Phi(x)\|_{\mathfrak{G}^x, \alpha} \; < \; \infty \; , \qquad \alpha \in \N_0 \; . $$

Within our more general framework, we investigate to what extent these uniformity conditions can be relaxed while still ensuring that $\delta_\Phi$ defines a continuous derivation on $\bb{A}_\infty$.

 \smallskip

In the first paper of this series, we addressed this question in the context of compact operators, establishing sufficient conditions for continuity in terms of the spatial growth of the norms of the corresponding $0$-chains. In Section~\ref{Section: Spatial Derivations}, we extend these results to the spatial Fréchet algebras introduced in the present work. In particular, we consider $0$-chains satisfying growth conditions of the form
$$ \|\Phi(x)\|_{\mathfrak{G}^x, \alpha} \; \leqslant \;  C_\alpha (1 + d(x,x_0))^{s_\alpha} \; , \qquad x \in X \; ,$$
with exponents $s_\alpha \in \R_{\geq 0}$ and for some reference point $x_0 \in X$. These spatial growth conditions are formulated precisely in Hypotheses~\eqref{eq:H1-a} and~\eqref{eq:H1-b} of Section~\ref{section: The problem of lifting the spatial derivation}, under which we establish the following result.

\begin{theorem}[Sufficient growth conditions for continuity]\label{Theorem 1 intro}
Let $\Phi:X\to\bb{A}_\infty$ be a $0$-chain satisfying Hypotheses~\eqref{eq:H1-a} and~\eqref{eq:H1-b}. Then the corresponding formal derivation $\delta_\Phi$ is well-defined on $\bb{A}_\infty$ and continuous with respect to its Fréchet topology (see Proposition~\ref{Prop: 0-chain and continuous derivation general setting}).
\end{theorem}

Having established sufficient conditions for the continuity of spatially defined derivations, we turn to the question of whether these derivations generate dynamics on the corresponding Fréchet algebras. In the setting of $C^*$-algebras, it is well known that every globally defined derivation is automatically continuous~\cite{sakaiBounded}. Moreover, every bounded symmetric derivation generates a uniformly continuous one-parameter group of $*$-automorphisms. In contrast, continuity with respect to a Fréchet topology does not, in general, guarantee that a derivation generates such a group.

 \smallskip

The general problem of establishing sufficient conditions for linear operators on locally convex spaces to generate 
strongly continuous semigroups was addressed by Yosida and Phillips (see, for instance,~\cite[Chapter IX]{Yosida}). However, the resolvent conditions appearing in their generation theorems can be difficult to verify for operators arising from spatially distributed interactions. In the particular setting of quantum spin systems, the problem of constructing dynamics associated with spatially growing interactions has been studied in~\cite{Teufel-Generated-Spatially-Growing}, where the norms of the local interaction terms are allowed to grow at most linearly with the distance from a fixed reference point. Within our more general framework, we seek sufficient conditions for dynamical generation formulated directly in terms of the spatial properties of the corresponding $0$-chains and their associated local dynamics.

 \smallskip

In particular, a counterexample presented in the first paper of this series~\cite{PartI} shows that the spatial growth conditions in Hypotheses~\eqref{eq:H1-a} and~\eqref{eq:H1-b}, although sufficient to guarantee the continuity of the associated derivation, are not sufficient to ensure the existence of a strongly continuous one-parameter group of automorphisms. This motivates the introduction of an additional condition that accounts for the spatial propagation induced by the local dynamics.

 \smallskip

In Section~\ref{section: The problem of lifting the spatial derivation}, we formulate this additional condition in terms of the dynamics generated by suitable local truncations of a $0$-chain. More precisely, Hypothesis~\eqref{eq:H2} concerns the commutators between an initially local observable evolved under the truncated dynamics and suitable local approximations of the interaction terms excluded from the truncation. It requires the sum of their norms to decay faster than any inverse power of the truncation scale, uniformly on compact time intervals. In other words, this condition controls the effect of increasingly distant interaction terms on the evolution of local observables.

 \smallskip

Together with the spatial growth conditions introduced above, this hypothesis allows us to establish the second main result of the present work.

\begin{theorem}[Dynamical generation]\label{Theorem 2 intro}
Let $\Phi: X \rightarrow \bb{A}_\infty$ be a $0$-chain satisfying Hypotheses~\eqref{eq:H1-a},~\eqref{eq:H1-b}, and~\eqref{eq:H2}. Then the corresponding derivation $\delta_\Phi$ generates a unique one-parameter group of $*$-automorphisms of $\bb{A}_\infty$ that is strongly continuous with respect to the Fréchet topology. Moreover, this group extends to a strongly continuous one-parameter group of $*$-automorphisms of the underlying $C^*$-algebra $\bb{A}$, and $\bb{A}_\infty$ is a core for its generator (see Theorem~\ref{thm:integration_derivation} and Remark~\ref{Remark: core infinitesimal generator}).
\end{theorem}

Compared with~\cite{Teufel-Generated-Spatially-Growing}, Hypotheses~\eqref{eq:H1-a} and~\eqref{eq:H1-b} allow polynomial, and not only linear, spatial growth of the $0$-chain, while~\eqref{eq:H2} replaces the Lieb--Robinson-type bounds used there by a weaker decay requirement.

 \smallskip

Finally, we illustrate this result through two examples in the context of quantum spin systems. In the first example, we consider uniform $0$-chains, for which Hypothesis~\eqref{eq:H2} can be verified by means of Lieb--Robinson bounds. The second example illustrates that the applicability of our result is not restricted to dynamics satisfying such bounds: its time-one map is the automorphism of~\cite{JulianLiebRobinson} that violates the Lieb--Robinson condition.

\smallskip

\noindent
{\bf Structure of the paper.} In Section~\ref{Section: Spatial Frechet Structures}, we introduce the Fréchet algebras associated with an AF filtration and discuss their polynomial equivalence. In Section~\ref{Section: Spatial Frechet algebras over X}, we incorporate the spatial structure and discuss the examples of compact operators, quantum spin algebras, and acyclic graph $C^*$-algebras. In Section~\ref{Section: Spatial Derivations}, we prove Theorem~\ref{Theorem 1 intro}. Finally, in Section~\ref{section: The problem of lifting the spatial derivation}, we prove Theorem~\ref{Theorem 2 intro} and present the corresponding examples.

\smallskip

\noindent
{\bf Acknowledgements.}
The authors gratefully acknowledge the support provided by the grant \emph{Fondecyt Regular - 1230032}. J.G. also thanks the Vice Presidency of Research and Creation at Universidad de los Andes for its financial support through project No. INV-2025-220-3480, as well as the Faculty of Sciences of Universidad de los Andes through project No. INV-2026-230-3641.

\smallskip

\noindent
{\bf Conflict of interest statement.}
The authors certify that they have no affiliations with or involvement in any organization or entity with any financial interest (such as honoraria; educational grants; participation in speakers' bureaus; membership, employment, consultancies, stock ownership, or other equity interest; and expert testimony or patent-licensing arrangements), or non--financial interest (such as personal or professional relationships, affiliations, knowledge or beliefs) in the subject matter or materials discussed in this manuscript.

\smallskip

\noindent
{\bf Data availability statement.}
No datasets were generated or analyzed during the current study.

\smallskip

\noindent
{\bf Use of artificial intelligence statement.}
During the preparation of this work, the authors used Claude \emph{Opus 5} (Anthropic) to improve the linguistic quality, grammatical accuracy, and readability of the manuscript. The tool was also employed to cross-check the algebraic consistency and overall correctness of the calculations presented in the various theorems. All AI-generated outputs were subsequently thoroughly reviewed, independently verified, and edited by the authors, who take full responsibility for the mathematical accuracy, academic integrity, and final scientific content of the published article.

\section{Fréchet structures on AF algebras}\label{Section: Spatial Frechet Structures}

In this section, we construct a Fréchet subalgebra of an AF $C^*$-algebra using its finite-dimensional approximating structure. We first recall the definition of AF algebras and then use an increasing sequence of finite-dimensional subalgebras to define a Fréchet $*$-algebra whose topology captures how rapidly elements can be approximated by these subalgebras. We also establish some basic properties of the resulting algebra.

\medskip

Recall that a $C^*$-algebra $\bb{A}$ is called an approximately finite-dimensional (AF) algebra if it can be realized as the inductive limit of a sequence of finite-dimensional $C^*$-algebras. Equivalently, there exists an increasing sequence $\mathfrak{G} = \{\bb{A}_n\}_{n \in \N_0}$ of finite-dimensional $C^*$-subalgebras of $\bb{A}$ such that
$$ \bb{A} \; = \; \overline{\bigcup_{n \in \N_0} \bb{A}_n}^{\|\cdot\|} \; .$$
We denote by $\bb{A}_{\rm loc} = \bigcup_{n \in \N_0} \bb{A}_n$ the corresponding local $*$-algebra.

 \smallskip

\noindent Given such a sequence $\mathfrak{G}$, we introduce a Fréchet $*$-subalgebra of $\bb{A}$ by considering the rate at which its elements can be approximated by the finite-dimensional subalgebras $\bb{A}_n$.

\begin{definition}\label{Definition: General def Frechet algebra}
Let $\bb{A}$ be an AF-algebra, and let $\mathfrak{G} = \{\bb{A}_n\}_{n \in \N_0}$ be an increasing sequence of finite-dimensional $C^*$-subalgebras whose union is norm dense in $\bb{A}$. Define
$$ f^{\mathfrak{G}} : \N_0 \times \bb{A} \to \R_{\geq 0}, \qquad 
f^{\mathfrak{G}}(r,A) := \inf_{B \in \bb{A}_r} \|A - B\|.$$
For each $\alpha \in \N_0$, define
$$
\|A\|_{\mathfrak{G},\alpha} \; := \; \|A\| + \sup_{r \in \N_0} (1 + r)^\alpha \, f^{\mathfrak{G}}(r,A).
$$
We define the subspace of \emph{rapidly approximable elements} by
$$
\bb{A}_\infty^{\mathfrak{G}} \; := \; \left\{ A \in \bb{A} \; : \; \|A\|_{\mathfrak{G},\alpha} < \infty \ \text{for all } \alpha \in \N_0 \right\}.
$$
\end{definition}

In other words, $\bb{A}_\infty^{\mathfrak{G}}$ consists of those elements of $\bb{A}$ whose approximation errors decay faster than any inverse polynomial in $r$. Equivalently, $A \in \bb{A}_\infty^{\mathfrak{G}}$ if and only if $f^{\mathfrak{G}}(\cdot, A) \in \s{S} (\N_0),$ where $\s{S}(\N_0)$ denotes the space of rapidly decreasing sequences (see~\cite[Appendix]{PartI}).

\begin{remark}\label{Remark: approximant attained}
Since each $\bb{A}_r$ is finite-dimensional, the infimum in the definition of $f^{\mathfrak{G}}(r, A)$ is attained for every $A \in \bb{A}$ and $r \in \N_0$. Indeed, any minimizing sequence in $\bb{A}_r$ is bounded and therefore admits a convergent subsequence. Consequently, there exists $A|_r \in \bb{A}_r$ such that
$$ f^{\mathfrak{G}}(r, A) \; = \; \|A - A|_r \| \; .
$$
Moreover, if $A$ is self-adjoint, the element $A|_r$ can also be chosen self-adjoint. To see this, let $A|_r \in \bb{A}_r$ attain the infimum. Then
$$f^{\mathfrak{G}}(r, A) \; \leqslant \; \left\|A - \frac{A|_r + A|_r^*} {2}\right\| \; \leqslant \; \|A - A|_r\| = f^{\mathfrak{G}}(r, A) \; .$$ 
Thus, the self-adjoint part of $A|_r$ also attains the infimum.
\hfill $\blacktriangleleft$
\end{remark}

\noindent The following proposition shows that $\bb{A}_\infty^{\mathfrak{G}}$ carries a natural Fréchet $*$-algebra structure. Since its proof is analogous to that of~\cite[Proposition 2.3]{PartI}, we omit it here.

\begin{proposition}\label{Proposition: Properties General Frechet algebra}
Let $\bb{A}$ be an AF $C^*$-algebra, and let $\mathfrak{G} = \{\bb{A}_n\}_{n \in \N_0}$ be an increasing sequence of finite-dimensional $C^*$-subalgebras whose union is norm-dense in $\bb{A}$. Then $\bb{A}_\infty^{\mathfrak{G}}$ is a $*$-subalgebra of $\bb{A}$, and the family of norms $\{\|\cdot\|_{\mathfrak{G},\alpha}\}_{\alpha \in \N_0}$ is submultiplicative, up to the factor $\frac{3}{2}$, on $\bb{A}_\infty^{\mathfrak{G}}$: for any $\alpha \in \N_0$,
$$\|AB\|_{\mathfrak{G}, \alpha} \; \leqslant \; \frac{3}{2} \|A\|_{\mathfrak{G}, \alpha} \, \|B\|_{\mathfrak{G}, \alpha} \; .$$

\noindent Moreover, $\bb{A}_\infty^{\mathfrak{G}}$ coincides with the Fréchet completion of $\bb{A}_{\mathrm{loc}}$ with respect to the family $\{\|\cdot\|_{\mathfrak{G},\alpha}\}_{\alpha \in \N_0}$. In particular, $\bb{A}_\infty^{\mathfrak{G}}$ is a Fréchet $*$-algebra.
\end{proposition}

It is worth emphasizing that the construction of $\bb{A}_\infty^{\mathfrak{G}}$ depends on the choice of the approximating sequence $\mathfrak{G}$. The corresponding norms measure how rapidly an element of $\bb{A}$ can be approximated by the finite-dimensional subalgebras $\bb{A}_n$, and, as shown in Proposition~\ref{Proposition: Properties General Frechet algebra}, $\bb{A}_\infty^{\mathfrak{G}}$ is the Fréchet completion of the associated local algebra $\bb{A}_{\mathrm{loc}}$. In particular, a different choice of approximating sequence may lead to a different local algebra. In this case, the two constructions do not even share the same underlying local structure, making a direct comparison of their approximation rates meaningless. To illustrate this, consider the algebra $\bb{K}$ of compact operators on a separable Hilbert space $\s{H}$, as discussed in~\cite[Section 2.2]{PartI}. Given an orthonormal basis $\Psi = \{\psi_k\}_{k \in \Z}$ of $\s{H}$, one may choose another orthonormal basis $\Phi = \{\varphi_k\}_{k \in \Z}$ such that $\varphi_1$ is a scalar multiple of
$$\sum_{k \in \Z} \frac{1}{1 + |k|} \, \psi_k \; .$$
The corresponding sequences of finite-dimensional subalgebras then define different local algebras, although both are norm-dense in $\bb{K}$.

 \smallskip

\noindent Even when two approximating sequences define the same local algebra, their associated Fréchet algebras need not coincide. To illustrate this, consider again the algebra of compact operators $\bb{K}$ with the approximating sequence $\mathfrak{G} = \{\bb{A}_n\}_{n \in \N_0}$ determined by the orthonormal basis $\Psi$, where $\bb{A}_n$ is the space of operators supported on the subspace spanned by $\{\psi_{-n}, \ldots, \psi_n\}$. Now, consider a second sequence $\mathfrak{G}' = \{\bb{B}_n\}_{n \in \N_0}$ defined by
$$ \bb{B}_n \; := \; \bb{A}_{g(n)}, \qquad g(n) \; = \; 2^{n} \; .$$
Although both sequences define the same local algebra, their different rates of approximation give rise to distinct Fréchet algebras. For instance, consider the compact operator
$$A \; = \; \sum_{n \in \Z} \frac{1}{1 + |n|} \ket{\psi_n} \bra{\psi_n} \; .$$
A straightforward computation yields
$$f^\mathfrak{G}(r, A) \; = \; \frac{1}{2 + r} \, , \qquad f^{\mathfrak{G}'}(r, A) \; = \; \frac{1}{2 + 2^r} \; .$$
Thus, $A$ belongs to $\bb{K}_\infty^{\mathfrak{G}'}$ but not to $\bb{K}_\infty^{\mathfrak{G}}$, showing that the two Fréchet algebras are distinct.

\medskip

The two examples above suggest that, when comparing Fréchet $*$-algebras arising from different approximating sequences, we should take into account both their underlying local algebras and the relative growth of the sequences. We first restrict our attention to sequences $\mathfrak{G} = \{\bb{A}_n\}_{n \in \N_0}$ and $\mathfrak{G}' = \{\bb{B}_n\}_{n \in \N_0}$ defining the same local algebra, that is,
$$ \bigcup_{n \in \N_0} \bb{A}_n \; = \; \bigcup_{n \in \N_0} \bb{B}_n \; .$$
As the second example shows, this condition alone does not guarantee that the associated Fréchet algebras coincide. We therefore introduce the following notion of polynomial equivalence, which imposes an additional condition on the relative growth of the two approximating sequences.

\begin{definition}
Let $\mathfrak{G} = \{\bb{A}_n\}_{n \in \N_0}$ and $\mathfrak{G}' = \{\bb{B}_n\}_{n \in \N_0}$ be two increasing sequences of finite-dimensional $C^*$-subalgebras of an AF algebra $\bb{A}$. We say that $\mathfrak{G}$ and $\mathfrak{G}'$ are \emph{polynomially equivalent} if there exist strictly increasing polynomial functions
$$
p_{\mathfrak{G} \to \mathfrak{G}'} , \; p_{\mathfrak{G}' \to \mathfrak{G}} : \N_0 \to \N_0
$$
such that, for all $n, m \in \N_0$,
$$
\bb{A}_n \subseteq \bb{B}_{\,p_{\mathfrak{G} \to \mathfrak{G}'}(n)}, 
\qquad 
\bb{B}_m \subseteq \bb{A}_{\,p_{\mathfrak{G}' \to \mathfrak{G}}(m)}.
$$
\end{definition}

\begin{proposition}\label{Prop: equivalent Frechet algebras}
	Let $\mathfrak{G} = \{\bb{A}_n\}_{n \in \N_0}$ and $\mathfrak{G}' = \{\bb{B}_n\}_{n \in \N_0}$ be two polynomially equivalent approximating sequences of an AF $C^*$-algebra $\bb A$. Then
$$ \bb{A}_\infty^{\mathfrak{G}} \; = \; \bb{A}_\infty^{\mathfrak{G}'}
$$
as $*$-subalgebras of $\bb{A}$. Moreover, the identity map
$$
\mathrm{id} : \bb{A}_\infty^{\mathfrak{G}} \longrightarrow \bb{A}_\infty^{\mathfrak{G}'}
$$
is a homeomorphism with respect to the corresponding Fréchet topologies.
\end{proposition}
\begin{proof}
	The equality $\bigcup_{n} \bb{A}_n = \bigcup_{m} \bb{B}_m$ follows directly from the assumptions.

 \smallskip

\noindent Set $d :=  \deg(p_{\mathfrak{G} \to \mathfrak{G}'})$, and, for each $r \in \N_0$, define
$$I_r \; := \; \{p_{\mathfrak{G} \to \mathfrak{G}'}(r), \ldots, p_{\mathfrak{G} \to \mathfrak{G}'}(r + 1) - 1\} \; .$$
Let $A \in \bb{A}_\infty^{\mathfrak{G}}$ and fix $\alpha \in \N_0$. Since $f^{\mathfrak{G}'}(\cdot, A)$ is decreasing and $\bb{A}_r \subseteq \bb{B}_{p_{\mathfrak{G} \to \mathfrak{G}'}(r)}$, we obtain
	\begin{align*}
	\sup_{s \in I_r} (1 + s)^\alpha f^{\mathfrak{G}'}(s, A) \; &\leqslant \; (p_{\mathfrak{G} \to \mathfrak{G}'}(r + 1))^\alpha f^{\mathfrak{G}'}(p_{\mathfrak{G} \to \mathfrak{G}'}(r), A)\\
	&\leqslant \; (p_{\mathfrak{G} \to \mathfrak{G}'}(r + 1))^\alpha f^\mathfrak{G}(r, A) \\
	&\leqslant \; C_\alpha \ (1 + r)^{d \alpha} f^\mathfrak{G}(r, A),
	\end{align*}
	where $C_\alpha > 0$ depends only on $\alpha$ and $p_{\mathfrak{G} \to \mathfrak{G}'}$. On the other hand, since $f^{\mathfrak{G}'}(s, A) \leq \|A\|$ for all $s$,
	$$\sup_{0 \leq s < p_{\mathfrak{G} \to \mathfrak{G}'}(0)} (1 + s)^\alpha f^{\mathfrak{G}'}(s, A) \; \leqslant \; (1 + p_{\mathfrak{G} \to \mathfrak{G}'}(0))^\alpha \|A\|.$$	 
	 Therefore, there exists $C_\alpha' > 0$ such that
	$$\|A\|_{\mathfrak{G}', \alpha} \; \leqslant \; C_\alpha' \, \|A\|_{\mathfrak{G}, d \alpha} \; .$$
	This shows that $\bb{A}_\infty^{\mathfrak{G}} \subseteq \bb{A}_\infty^{\mathfrak{G}'}$ and that the inclusion map is continuous with respect to the Fréchet topologies. Repeating the argument with the polynomial $p_{\mathfrak{G}' \to \mathfrak{G}}$ yields the reverse inclusion and the respective continuity. Therefore, the two Fréchet algebras are equal, and the identity map is continuous in both directions.
\end{proof}

\section{Spatial Fréchet $*$-algebras from compatible AF filtrations}\label{Section: Spatial Frechet algebras over X}

\subsection{The general construction}

We now extend the preceding construction by considering families of finite-dimensional approximating subalgebras indexed by a discrete separable metric space $(X, d)$. We impose compatibility conditions that relate the approximating sequences at different points and reflect the underlying geometry of $X$. This provides a spatial framework for the study of continuous derivations and the dynamics they generate in the next sections.

\medskip

Let $(X,d)$ be a discrete separable metric space. For $x \in X$ and $r \in \N_0$, define
$$ B_x(r) := \{y \in X : d(x,y) \leq r\}. $$
We assume that $(X, d)$ satisfies the uniform volume growth condition: there exist constants $\mu \in \N_0$ and $C_V > 0$ such that
    \begin{equation}\label{eq: Volume growth}
    \sup_{x \in X} |B_x(r)| \leq C_V \, (1 + r)^{\mu}, \qquad \text{for all } r \in \N_0.
    \end{equation}

We now associate with each point $x \in  X$ an increasing sequence $\mathfrak{G}^x = \{\bb A_n^x\}_{n \in \N_0}$ of finite-dimensional $C^*$-subalgebras. We require these sequences to satisfy the following compatibility conditions, which reflect the metric structure of $X$.

\medskip

\noindent First, we assume that, for every $x,y \in X$ and every $n \in \N_0$,
\begin{equation}\label{eq: compatibility 1}
	\bb{A}^x_n \subseteq \bb{A}^y_{n + \lceil d(x,y) \rceil} \; .
\end{equation}
We also require that, for every $x, y \in X$ and $n,m \in \N_0$ satisfying $ n + m < d(x,y),$
\begin{equation}\label{eq: compatibility 2}
	 [\bb{A}^x_n, \bb{A}^y_m] = 0.
\end{equation}

\noindent The first condition controls how the approximation scales change with the choice of center, while the second expresses the commutativity of subalgebras associated with sufficiently separated points.

 \smallskip

\noindent By~\eqref{eq: compatibility 1}, the $C^*$-algebra $\bb{A} := \overline{\bigcup_{n \in \N_0}\bb{A}_n^x}$ is independent of the choice of $x \in X$. Moreover, for any $x, y \in X$, the approximating sequences $\mathfrak{G}^x$ and $\mathfrak{G}^y$ are polynomially equivalent. 
Thus, by Proposition~\ref{Prop: equivalent Frechet algebras}, the corresponding Fréchet $*$-algebras coincide, and the identity map is a homeomorphism for the corresponding Fréchet topologies. This motivates the following definition.

\begin{definition}\label{Def: Frechet algebra over X}
Let $(X,d)$ be a discrete separable metric space satisfying the volume growth condition~\eqref{eq: Volume growth}, and let $\{\mathfrak{G}^x\}_{x\in X}$ be a family of approximating sequences satisfying~\eqref{eq: compatibility 1} and~\eqref{eq: compatibility 2}. We define the associated \emph{spatial Fréchet $*$-algebra} by
$$ \bb{A}_\infty \; := \; \bb{A}_\infty^{\mathfrak{G}^x}, $$
where $x \in X$ is arbitrary.
\end{definition}
We now illustrate how this construction arises naturally in three different settings: compact operators, quantum spin algebras over Delone sets and certain $C^*$-algebras associated with acyclic graphs.

\subsection{Compact operators}\label{Subsection: compact operators}
Let $\Psi = \{\psi_n\}_{n \in \Z}$ be an orthonormal basis of a separable Hilbert space $\s{H}$, and consider $\bb{A} = \bb{K}(\s{H})$ with $X = \Z$ equipped with the metric $d(j,k) = |j - k|$. For each $j \in \Z$ and $n \in \N_0$, let $\bb{A}^j_n := \bb{K}_{j, n}$ be the algebra of operators supported on $\operatorname{span}\{\psi_{j - n}, \ldots, \psi_{j + n}\}$, as in~\cite[Section 2.1]{PartI}. 

\smallskip

\noindent Then~\eqref{eq: Volume growth} holds with $\mu = 1$, while~\eqref{eq: compatibility 1} follows from $\bb{K}_{j, n} \subseteq \bb{K}_{k, n + |j - k|}$. Moreover,~\eqref{eq: compatibility 2} holds because operators supported on orthogonal subspaces have vanishing products. The resulting spatial Fréchet algebra $\bb{A}_\infty$ coincides with the algebra $\bb{K}_\infty$ studied in~\cite{PartI}.

\subsection{Quantum spin algebras}\label{Subsection: quantum spin algebras}
Let $X \subset \R^n$ be a Delone set, equipped with the metric induced by the Euclidean distance. Recall that $X$ is uniformly discrete and relatively dense, meaning that
$$ \varepsilon \; := \; \inf_{\substack{x, y \in X \\ x \ne y}} \|x - y \| \; >  \; 0, \qquad \Delta \; := \;\sup_{z \in \R^n}\inf_{x \in X} \| z - x \| \; < \; \infty. $$
These properties ensure that $X$ satisfies the uniform volume growth condition~\eqref{eq: Volume growth}.

 \smallskip

\noindent To each site $x \in X$, we associate a finite-dimensional matrix algebra $\bb{A}(\{x\}) \cong \operatorname{Mat}_{n_x}(\C)$ for some $n_x \in \N$. For every finite subset $\Lambda \subset X$, let
$$ \bb{A}(\Lambda) \; := \; \bigotimes_{x \in \Lambda} \bb{A}(\{x\}) $$
denote the algebra of observables supported in $\Lambda$. Whenever $\Lambda \subseteq \Sigma$, we identify $\bb{A}(\Lambda)$ with a subalgebra of $\bb{A}(\Sigma)$ through the natural embedding $ A \mapsto A \otimes \mathbf{1}_{\Sigma \setminus \Lambda}$. In particular, observables supported on disjoint subsets commute.

 \smallskip

\noindent The corresponding quasi-local spin algebra is the $C^*$-algebra
$$ \bb{A} \; := \; \overline{\bigcup_{\Lambda \subset X , \; |\Lambda| < \infty} \bb{A}(\Lambda)}. $$

\noindent For each $x \in X$, consider the approximating sequence
$$ \mathfrak{G}^x \; = \; \{\bb{A}(B_x(n))\}_{n \in \N_0} \; . $$

\noindent The geometry of the metric balls ensures that $B_x(n) \subseteq B_y(n + \lceil d(x,y)\rceil)$ for every $x, y \in X$ and $n \in \N_0$. Moreover, $B_x(n) \cap B_y(m) = \varnothing$ whenever $n + m < d(x,y)$. Thus, the family $\{\mathfrak{G}^x\}_{x \in X}$ satisfies the compatibility conditions~\eqref{eq: compatibility 1} and~\eqref{eq: compatibility 2}. The corresponding spatial Fréchet $*$-algebra $\bb{A}_\infty$ is known, in this setting, as the \emph{algebra of almost-local observables}. For a detailed description of this algebra and its properties, see~\cite{JulianLiebRobinson}.

\subsection{Acyclic graph $C^*$-algebras}\label{Subsection: graph algebras}

We briefly recall the construction of graph $C^*$-algebras, following~\cite{Raeburn}. Let $E = (E^0, E^1, r, s)$ be a countable directed graph, where $E^0$ and $E^1$ denote the sets of vertices and edges, respectively, and $r, s: E^1 \to E^0$ are the range and source maps. We assume that $E$ is locally finite, meaning that each vertex receives and emits only finitely many edges. Both sources and sinks are allowed.

 \smallskip

\noindent A finite path of length $n \geq 1$ is a sequence $\kappa = \kappa_1 \cdots \kappa_n$ of edges satisfying $s(\kappa_i) = r(\kappa_{i + 1})$ for $1 \leq i < n$. We write $|\kappa| = n$ for its length and define $r(\kappa) = r(\kappa_1)$ and $s(\kappa) = s(\kappa_n)$. Each vertex is regarded as a path of length zero, and $E^*$ denotes the set of all finite paths. A \emph{cycle} is a path $\kappa$ of positive length such that $r(\kappa) = s(\kappa)$. Throughout this subsection, we assume that $E$ is acyclic, that is, it contains no cycles.

 \smallskip

\noindent To incorporate the spatial structure of the graph, we equip $E^0$ with the graph distance $d_E$, defined as the length of the shortest path connecting two vertices in the underlying undirected graph. We assume that this graph is connected and that $(E^0, d_E)$ satisfies the uniform volume growth condition~\eqref{eq: Volume growth}.

 \smallskip

\noindent We now recall the $C^*$-algebraic construction associated with $E$. 

\begin{definition}
	A \emph{Cuntz--Krieger $E$-family} $\{P, S\}$ in a $C^*$-algebra $\bb{B}$ consists of mutually orthogonal projections $P = \{P_v\}_{v \in E^0}$ and partial isometries $S = \{S_e\}_{e \in E^1}$, satisfying the \emph{Cuntz--Krieger relations}:
$$ S_e^*S_e \; = \; P_{s(e)} \; , \qquad e \in E^1 \; ,$$
and
$$ P_v \; = \; \sum_{\substack{e \in E^1 \\ r(e) = v}} S_e S_e^* \; , \qquad v \in E^0, \quad r^{-1}(v)\neq \varnothing \; ,$$
whenever $v$ is not a source.
\end{definition}

\noindent Given a Cuntz--Krieger $E$-family $\{P,S\}$ in a $C^*$-algebra $\bb{B}$, we denote by $C^*(P,S)$ the $C^*$-subalgebra of $\bb{B}$ generated by the projections $\{P_v\}_{v\in E^0}$ and the partial isometries $\{S_e\}_{e\in E^1}$.

\noindent For our purposes, a particularly useful description of this algebra is given in terms of the paths in $E^*$. For each finite path $\kappa = \kappa_1 \cdots \kappa_n$ of positive length, we define $S_\kappa := S_{\kappa_1}\cdots S_{\kappa_n}$. If $\kappa$ has length zero, so that $\kappa = v \in E^0$, we set $S_v := P_v$. With this notation, Corollary 1.16 of~\cite{Raeburn} establishes that
$$ C^*(P,S) \; = \; \overline{\operatorname{span} \left\{S_\kappa S_\lambda^* : \, \kappa, \lambda \in E^*, \; s(\kappa) = s(\lambda)\right\}} \; . $$

\noindent The multiplication rule for these generators is given by
$$ (S_\kappa S_\lambda^*)(S_\sigma S_\eta^*) \; = \; 
\begin{cases}
	S_{\kappa\sigma'}S_\eta^* \; , & \text{if } \sigma = \lambda \sigma'  \text{ for some } \sigma' \in E^*, \\
	S_\kappa S_{\eta \lambda'}^* \; , & \text{if } \lambda = \sigma \lambda'  \text{ for some } \lambda' \in E^*,\\
	0, & \text{otherwise}.
\end{cases}
$$

\noindent Different Cuntz--Krieger $E$-families may generate $C^*$-algebras that are not isomorphic. However, \cite[Proposition 1.2]{Raeburn} establishes the existence of a $C^*$-algebra $C^*(E)$ generated by a Cuntz--Krieger $E$-family $\{p,s\}$ satisfying the following universal property: for any other Cuntz--Krieger $E$-family $\{P,S\}$ in a $C^*$-algebra $\bb{B}$, there exists a $*$-homomorphism $\pi_{P,S}: C^*(E) \longrightarrow \bb{B}$ such that
$$ \pi_{P,S}(p_v) = P_v, \qquad \pi_{P,S}(s_e) = S_e, $$
for all $v \in E^0$ and $e\in E^1$.

 \smallskip

\noindent Moreover, in~\cite[Corollary 1.22]{Raeburn} it is shown that this universal property characterizes $C^*(E)$ up to $*$-isomorphism. The algebra $C^*(E)$ is called the \emph{graph $C^*$-algebra} associated with $E$, and $\{p,s\}$ will henceforth denote its universal Cuntz--Krieger $E$-family.

\medskip

We now turn to the construction of the finite-dimensional subalgebras associated with the metric structure of $E$. For each $v \in E^0$ and $n \in \N_0$, let $\operatorname{Path}(B_v(n))$ denote the set of finite paths whose vertices all belong to $B_v(n)$, including paths of length zero. We define
$$ \bb{A} (B_v(n)) \; := \; \operatorname{span}\left\{s_\kappa s_\lambda^*: \kappa, \lambda \in \operatorname{Path}(B_v(n)), \; s(\kappa) = s(\lambda) \right\} \; .$$
Since $E$ is locally finite and acyclic, the ball $B_v(n)$ contains only finitely many vertices, and every path within it visits each vertex at most once. Hence, $\operatorname{Path}(B_v(n))$ is finite. Moreover, the multiplication rule described above ensures that $\bb{A}(B_v(n))$ is a $*$-subalgebra of $C^*(E)$. Thus, $\bb{A}(B_v(n))$ is a finite-dimensional $C^*$-subalgebra.

 \smallskip

\noindent For each $v \in E^0$, consider the approximating sequence
$$ \mathfrak{G}^v \; = \; \{\bb{A}(B_v(n))\}_{n \in \N_0} \; .$$
These subalgebras form an increasing sequence whose union is dense in $C^*(E)$ since every finite path has all its vertices in some ball $B_v(n)$. Furthermore, for any $v, w \in E^0$ and $n \in \N_0$, the inclusion $B_v(n) \subseteq B_w(n + d_E(v,w))$ implies that $\bb{A}(B_v(n)) \subseteq \bb{A}(B_w(n + d_E(v, w)))$.

 \smallskip

\noindent It remains to verify the commutation condition. For each $v \in E^0$ and $n \in \N_0$, consider the projection 
$$
P_{v, n} \; := \; \sum_{u \in B_v(n)} p_u.
$$
By the Cuntz--Krieger relations, $s_\kappa s_\lambda^* = p_{r(\kappa)}\, s_\kappa s_\lambda^*\, p_{r(\lambda)}$, and therefore we have $\bb{A}(B_v(n)) \subseteq P_{v,n} C^*(E) P_{v,n}$. Now, let $v, w \in E^0$ and $n, m \in \N_0$ such that $n + m < d_E(v,w)$. Since the balls $B_v(n)$ and $B_w(m)$ are disjoint and the vertex projections are mutually orthogonal, we have $P_{v,n} P_{w,m} = 0$, and therefore,
$$ \bb{A}(B_v(n)) \bb{A}(B_w(m)) \; = \; \bb{A}(B_w(m))\bb{A}(B_v(n)) \; = \; \{0\} \; .$$

\noindent Hence, the family $\{\mathfrak{G}^v\}_{v \in E^0}$ satisfies both compatibility conditions~\eqref{eq: compatibility 1} and~\eqref{eq: compatibility 2}, and therefore defines a spatial Fréchet algebra, which we denote by $C^*(E)_\infty$.

\section{Spatial derivations}\label{Section: Spatial Derivations}

We now turn to the study of derivations on the spatial Fréchet $*$-algebras constructed in the preceding section. Our main objective here is to establish sufficient conditions for their continuity with respect to the Fréchet topology.

 \smallskip

We begin by recalling some basic notions.

\begin{definition}
Let $\bb{A}$ be a $C^*$-algebra. A \emph{derivation} on $\bb{A}$ is a linear map $\delta: D(\delta) \to \bb{A}$, defined on a dense $*$-subalgebra $D(\delta) \subseteq \bb{A}$, satisfying the Leibniz rule
$$ \delta(A B) \; = \; \delta(A) B + A \delta(B), \qquad A, B \in D(\delta) \; .$$
The derivation $\delta$ is called \emph{symmetric} if $\delta(A^*) = \delta(A)^*$ for all $A \in D(\delta)$.
\end{definition}

In~\cite{PartI}, we studied this problem for the algebra of compact operators using the formalism of $0$-chains. We now extend this approach to the more general spatial framework introduced in the preceding section, seeking sufficient conditions on the growth of $0$-chains that guarantee continuity of the associated derivations.

\subsection{$0$-Chains}

One motivation for the formalism of $0$-chains comes from quantum spin algebras, where interactions describe the coupling between observables supported on finite regions. More precisely, an \emph{interaction} is a map $\Phi$ assigning to each finite subset $\Lambda \subseteq X$ a self-adjoint observable $\Phi(\Lambda) \in \bb{A}(\Lambda)$. Such an interaction formally defines a derivation $\delta_\Phi$ through
$$ \delta_\Phi(A) \; := \; \ii \sum_{\substack{\Lambda \subseteq X \\ |\Lambda| < \infty}} [\Phi(\Lambda), A] \; .$$
From a physical perspective, a basic requirement is that the local algebra $\bb{A}_{\rm loc}$ be contained in the domain of $\delta_\Phi$. In~\cite{Bratteli-Robinson-2}, decay conditions on the interaction terms $\Phi(\Lambda)$ are studied to ensure this property. Suitable decay assumptions also play a central role in establishing the existence of a dynamics on the $C^*$-algebra $\bb{A}$, a question to which we will return in the next section.

 \smallskip

\noindent Under stronger decay conditions, one can go further and ensure that the derivation is defined on the algebra $\bb{A}_\infty$ of almost-local observables and is continuous with respect to its Fréchet topology. A useful approach to studying these properties is to organize the contributions of an interaction in terms of observables associated with individual sites. For instance, in~\cite{Teufel_Automorphic_Equivalence} with $X = \Z^n$, the authors assign to each finite subset $\Lambda \subseteq \Z^n$ a point $C(\Lambda) \in \Lambda$, chosen according to its center of mass, and consider the family
$$ \Phi(x) \; := \; \sum_{\substack{\Lambda \subseteq \Z^n \\ C(\Lambda) = x}} \Phi(\Lambda) \; , \qquad x \in \Z^n \; .$$
Under suitable decay conditions, these sums define almost-local observables. Moreover, in~\cite[Lemma 2.7]{Teufel_Automorphic_Equivalence} the authors show that the resulting family defines the same derivation as the original interaction, acting continuously on the algebra of almost-local observables.

 \smallskip

\noindent This construction suggests a natural starting point for defining derivations that are continuous with respect to the Fréchet topology of the spatial $*$-algebras $\bb{A}_\infty$ introduced above. In~\cite{PartI}, we adopted this approach for the algebra of compact operators. We now extend the notion of a $0$-chain to the present spatial setting.

\begin{definition}
A \emph{$0$-chain} is a map $\Phi : X \longrightarrow \bb{A}_\infty$ such that for every $x \in X$,
$$
\Phi(x)^* = \Phi(x).
$$
To such a $0$-chain, one associates formally a derivation $\delta_\Phi$ on $\bb{A}$ given by
$$
\delta_\Phi(A) \; := \; \ii \sum_{x \in X} [\Phi(x), A].
$$
\end{definition}

\noindent The definition above raises the question of which conditions on a $0$-chain $\Phi$ ensure that $\delta_\Phi$ is well defined on $\bb{A}_{\rm loc}$ and, further, extends to a continuous derivation on $\bb{A}_\infty$. In~\cite{PartI}, we showed that every Fréchet-continuous derivation on the algebra of almost-local compact operators admits a representation by a $0$-chain whose spatial norms exhibit polynomial growth. Motivated by this result, we also formulated a sufficient condition for continuity in terms of spatial growth.

 \smallskip

\noindent In the context of quantum spin algebras, $0$-chains with linear spatial growth have also been studied in~\cite{Teufel-Generated-Spatially-Growing}. There, the authors consider estimates of the form
$$ \|\Phi(x)\|_{\mathfrak{G}^x, \alpha} \; \leqslant \; C_\alpha (1 + d(x,x_0)) \; , $$
where $x_0\in X$ is a fixed reference point, and establish continuity results. 

 \smallskip

\noindent We now establish a sufficient condition on the spatial growth of a $0$-chain that guarantees the continuity of its associated derivation on $\bb{A}_\infty$.

\begin{proposition}\label{Prop: 0-chain and continuous derivation general setting}
Let $\Phi : X \to \bb{A}_\infty$ be a $0$-chain satisfying the following power-type control of the spatial seminorms: for every $\alpha \in \N_0$ there exist constants $C_\alpha > 0$ and $s_\alpha \in \R_{\geq 0}$ such that
\begin{equation}\label{eq: power-type-growth general}
\|\Phi(x)\|_{\mathfrak{G}^x, \alpha} \; \leqslant \; C_\alpha \, (1 + d(x, x_0))^{s_\alpha}, 
\qquad x \in X,
\end{equation}
for some fixed $x_0 \in X$. Assume in addition that the exponents $\{s_\alpha\}_{\alpha \in \N_0}$ satisfy
\begin{equation}\label{eq: limSup powerBounds general}
\limsup_{\alpha \to \infty} (\alpha - s_\alpha) \; = \; +\infty \; .
\end{equation}
Then the derivation $\delta_{\Phi}$ associated with $\Phi$ defines a continuous derivation on $\bb{A}_\infty$ with respect to its Fréchet topology.
\end{proposition}

\begin{proof}
	For each $x \in X$, we construct a telescoping decomposition of an element $B \in \bb{A}_\infty$ using local approximations around $x$. Set $B_{x, 0} := 0$ and, for each $r \in \N$, choose $B_{x, r} \in \bb{A}_r^x$ such that
	$$ f^{\mathfrak{G}^{x}}(r, B) \; =  \; \|B - B_{x, r}\| \; .$$
	Observe that the sequence $\{B_{x, r}\}_{r \in \N}$ converges to $B$ in the Fréchet topology. Indeed, since $B_{x,r} \in \bb{A}_r^x$, we have $f^{\mathfrak{G}^x}(s, B - B_{x,r}) = f^{\mathfrak{G}^x}(s, B)$ for $s \geq r$, whereas $f^{\mathfrak{G}^x}(s, B - B_{x, r}) \leq f^{\mathfrak{G}^x}(r, B)$ for $s < r$. Consequently, for every $\alpha\in\N_0$,
	\begin{align*}
	\|B - B_{x, r}\|_{\mathfrak{G}^x, \alpha} \; &= \; f^{\mathfrak{G}^{x}}(r, B) + \sup_{s \geq 0}(1 + s)^\alpha f^{\mathfrak{G}^{x}}(s, B - B_{x, r}) \\
	&\leqslant \; f^{\mathfrak{G}^{x}}(r, B) + \sup_{s \geq r} (1 + s)^\alpha f^{\mathfrak{G}^{x}}(s, B) \; .
	\end{align*}
	Since $B \in \bb{A}_\infty$, the right-hand side above tends to $0$ as $r \to \infty$.

 \smallskip
	
	\noindent Writing $B_x^{(r)} := B_{x, r + 1} - B_{x, r}$ for $r \in \N_0$, we have, for every $\beta \in \N_0$,
\begin{equation}\label{eq0: Bounding telescoping terms}
\|B_{x}^{(r)}\|  \; \leqslant \; \|B - B_{x, r + 1}\| + \|B - B_{x, r}\|  \; \leqslant \; \frac{2}{(1 + r)^\beta} \, \|B\|_{\mathfrak{G}^{x}, \beta}.
\end{equation}
We then can write $B$ as the telescoping series 
$$ B \; = \; \sum_{r \in \N_0} B^{(r)}_x \; , $$
which, by estimate~\eqref{eq0: Bounding telescoping terms}, converges absolutely with respect to every norm $\|\cdot\|_{\mathfrak{G}^x, \alpha}$. Indeed, for any $\alpha \in \N_0$ and $\beta > \alpha + 1$, we have
\begin{align*}
\sum_{r \in \N_0} \|B_x^{(r)}\|_{\mathfrak{G}^x, \alpha} \; &\leqslant \; \sum_{r \in \N_0} \bigl(1 + (1 + r)^\alpha\bigr)\|B_x^{(r)}\|\\
&\leqslant \; 2 \|B\|_{\mathfrak{G}^x, \beta} \sum_{r \in \N_0} \frac{1 + (1 + r)^\alpha}{(1 + r)^\beta} \; < \; \infty.
\end{align*}

\noindent Fix $A \in \bb{A}_\infty$. Applying the preceding decomposition to each $\Phi(x)$, with localization centered at $x$, and to $A$, with localization centered at $x_0$, we obtain
$$\Phi(x) \; = \; \sum_{s = 0}^\infty \Phi(x)_x^{(s)} \, , \qquad \Phi(x)_x^{(s)} \in \bb{A}_{s + 1}^x \; ,$$
and
$$A \; = \; \sum_{r = 0}^\infty A_{x_0}^{(r)} \, , \qquad A_{x_0}^{(r)} \in \bb{A}_{r + 1}^{x_0} \; .$$
The derivation $\delta_\Phi$ can therefore be formally expressed as
$$ \delta_\Phi(A)  \; = \; \ii \sum_{x \in X} \sum_{r = 0}^\infty \sum_{s = 0}^\infty [\Phi(x)_{x}^{(s)}, A^{(r)}_{x_0}] \; .$$
Fix $\alpha \in \N_0$. By the locality condition~\eqref{eq: compatibility 2}, the commutator $[\Phi(x)_{x}^{(s)}, A^{(r)}_{x_0}]$ vanishes whenever $d(x, x_0) > r + s + 2$. For those $x \in X$ such that $d(x, x_0) \leq 2 + r + s$, condition~\eqref{eq: compatibility 1} implies that $\Phi(x)_x^{(s)} \in \bb{A}^{x_0}_{3 + 2s + r}$, and hence $[\Phi(x)_{x}^{(s)}, A^{(r)}_{x_0}]$ also belongs to $\bb{A}^{x_0}_{3 + 2s + r}$.

 \smallskip

\noindent Using the definition of the norms $\|\cdot\|_{\mathfrak{G}^{x_0}, \alpha}$ and estimate~\eqref{eq0: Bounding telescoping terms}, we obtain 
\begin{equation}\label{eq1: Bounding telescoping terms}
	\begin{aligned}
		\|[\Phi(x)^{(s)}_{x}, A^{(r)}_{x_0}]\|_{\mathfrak{G}^{x_0}, \alpha} \; &\leqslant \; 4(4 + 2s + r)^\alpha \|\Phi(x)^{(s)}_{x}\| \, \|A^{(r)}_{x_0}\| \\
	&\leqslant \; D_\alpha (1 + s + r)^{\alpha} \frac{\|\Phi(x)\|_{\mathfrak{G}^x, \beta}}{(1 + s)^\beta} \frac{\|A\|_{\mathfrak{G}^{x_0}, \gamma}}{(1 + r)^\gamma},
	\end{aligned}
\end{equation}
where $D_\alpha > 0$ depends only on $\alpha$. 

\noindent We also have the following estimate. Using the growth condition~\eqref{eq: power-type-growth general} and the uniform volume growth~\eqref{eq: Volume growth} for $X$, we obtain
\begin{align}\label{eq2: Bounding telescoping terms}
	\sum_{\substack{x \in X \\ d(x, x_0) \leqslant r + s + 2}} \|\Phi(x)\|_{\mathfrak{G}^x, \beta} \; \leqslant \; C_\beta \sum_{\substack{x \in X \\ d(x, x_0) \leqslant r + s + 2}} (1 + d(x, x_0))^{s_\beta} \; \leqslant \; C_V C_\beta (3 + r + s)^{s_\beta + \mu}.
\end{align}
Combining~\eqref{eq1: Bounding telescoping terms} and~\eqref{eq2: Bounding telescoping terms}, we obtain
\begin{align*}
	\|\delta_\Phi(A)\|_{\mathfrak{G}^{x_0}, \alpha} \; &\leqslant \; \sum_{r \geq 0} \sum_{s \geq 0} \sum_{\substack{x \in X \\ d(x, x_0) \leqslant r + s + 2}} \|[\Phi(x)^{(s)}_{x}, A^{(r)}_{x_0}]\|_{\mathfrak{G}^{x_0}, \alpha} \\
	&\leqslant \; D_\alpha \|A\|_{\mathfrak{G}^{x_0}, \gamma} \sum_{r \geq 0} \sum_{s \geq 0} \frac{(1 + s + r)^{ \alpha}}{(1 + s)^\beta (1 + r)^\gamma} \sum_{\substack{x \in X \\ d(x, x_0) \leqslant r + s + 2}} \|\Phi(x)\|_{\mathfrak{G}^x, \beta} \\
	&\leqslant \; D_\alpha C_V C_\beta  \|A\|_{\mathfrak{G}^{x_0}, \gamma} \sum_{r \geq 0} \sum_{s \geq 0}\frac{(3 + s + r)^{\alpha + s_\beta + \mu}}{(1 + s)^\beta (1 + r)^\gamma} \\
	&\leqslant \;  D_\alpha C_V C_\beta  \|A\|_{\mathfrak{G}^{x_0}, \gamma} \left(\sum_{s \geq 0}\frac{(3 + s)^{ \alpha + s_\beta + \mu}}{(1 + s)^\beta}\right)\left(\sum_{r \geq 0}\frac{(3 + r)^{\alpha + s_\beta + \mu}}{(1 + r)^\gamma}\right).
\end{align*}
By condition~\eqref{eq: limSup powerBounds general}, we can choose $\beta$ sufficiently large such that the sum over $s$ above converges. Once $\beta$ is fixed, we then choose $\gamma$ sufficiently large to ensure convergence of the series over $r$. Thus, the formal expansion converges absolutely in each norm $\| \cdot\|_{\mathfrak{G}^{x_0}, \alpha}$, and the resulting estimation establishes the Fréchet continuity of $\delta_\Phi$.

\smallskip

\noindent It remains to check that the triple series coincides with $\delta_\Phi(A)$ and that $\delta_\Phi$ is a derivation. Since the telescoping expansions of $\Phi(x)$ and $A$ converge absolutely in the Fréchet topology, for each $x \in X$ we have $[\Phi(x), A] = \sum_{r, s \geq 0}[\Phi(x)_x^{(s)}, A_{x_0}^{(r)}]$. The absolute convergence of the triple series established above allows us to rearrange the sums, showing that it coincides with the formal expression for $\ii \sum_{x \in X}[\Phi(x), A]$. Hence, $\delta_\Phi(A)$ is well defined, and the preceding estimate establishes its Fréchet continuity.

\smallskip

\noindent Finally, every finite partial sum of $\ii\sum_{x\in X}[\Phi(x),\cdot]$ is a symmetric derivation. Since these partial sums converge in the Fréchet topology and multiplication is continuous, the Leibniz rule and the symmetry property pass to the limit.

\end{proof}

\section{Generated Dynamics}\label{section: The problem of lifting the spatial derivation} 

The spatial growth conditions on $0$-chains introduced in the preceding section guarantee the Fr\'echet continuity of their associated derivations; however, these do not necessarily ensure the existence of a dynamics. Indeed, in~\cite{PartI}, we constructed a $0$-chain $\Phi$ on $\bb{K}_\infty$ (see Subsection~\ref{Subsection: compact operators}) satisfying the hypotheses of Proposition~\ref{Prop: 0-chain and continuous derivation general setting} whose associated derivation $\delta_\Phi$ does not generate a one-parameter group of automorphisms of $\bb{K}_\infty$ that is strongly continuous with respect to its Fréchet topology. This raises the question of what additional conditions can guarantee dynamical generation.

 \smallskip

\noindent One approach to this problem can be found in the theory of quantum lattice systems. In~\cite{Teufel-Generated-Spatially-Growing}, the authors study $0$-chains with at most linear spatial growth and suitable Lieb--Robinson-type bounds for the corresponding finite-volume dynamics, establishing the existence of a strongly continuous one-parameter group of automorphisms.

 \smallskip

\noindent Our aim is to establish sufficient conditions for dynamical generation in the present spatial setting. We begin by specifying the notion of generation considered throughout this section.

\begin{definition}\label{Definition: One Parameter Frechet}
	Let $\delta: \bb{A}_\infty \rightarrow \bb{A}_\infty$ be a Fréchet-continuous derivation. We say that $\delta$ generates a \emph{Fréchet-strongly continuous one-parameter group of automorphisms} $T: \R \rightarrow \operatorname{Aut}(\bb{A}_\infty)$ (throughout, $\operatorname{Aut}$ denotes the group of $*$-automorphisms) if the following conditions hold:
	\begin{enumerate}
		\item For each $t \in \R$, the map $T_t: \bb{A}_\infty \rightarrow \bb{A}_\infty$ is continuous. That is, for every $x \in X$ and $\alpha \in \N_0$, there exist $C > 0$ and $\beta \in \N_0$, depending on $t$, $x$ and $\alpha$, such that
		$$\|T_t(A)\|_{\mathfrak{G}^x, \alpha} \; \leqslant \; C \ \|A\|_{\mathfrak{G}^x, \beta}, \qquad \forall \, A \in \bb{A}_\infty \; .$$
		\item $T$ satisfies the group property, namely
		\[
		T_0 \; = \; \operatorname{Id}_{\bb{A}_\infty} \;, \qquad T_{t + s} \; = \; T_t \circ T_s \]
		for all $t,s \in \R$.
		\item For each $A \in \bb{A}_\infty$, the map $t \mapsto T_t(A)$ is continuous.
		\item For each $A \in \bb{A}_\infty$ and $t_0 \in \R$, 
		$$\lim_{h \to 0} \frac{T_{t_0 + h}(A) - T_{t_0}(A)}{h} \; = \; T_{t_0}(\delta(A)) \; ,$$
		where the limit is taken in the Fr\'echet sense. 
	\end{enumerate}
\end{definition}
\begin{remark}
By the equivalence of the Fr\'echet topologies associated with the approximating sequences $\{\mathfrak{G}^x\}_{x \in X}$, it suffices to verify the continuity condition for a fixed reference point $x_0 \in X$.
\hfill $\blacktriangleleft$
\end{remark}

We introduce two hypotheses adapted to the spatial Fr\'echet setting, concerning the spatial growth of a $0$-chain $\Phi: X \to \bb{A}_\infty$ and its associated finite-volume dynamics. The first recalls the sufficient condition for Fr\'echet continuity established in Proposition~\ref{Prop: 0-chain and continuous derivation general setting}.

\medskip

\noindent \textbf{(H1) Power-type spatial growth.} There exists $x_0 \in X$ such that, for every $\alpha \in \N_0$, there are constants $C_\alpha > 0$ and $s_\alpha \geq 0$ satisfying
\begin{equation}\label{eq:H1-a}
\|\Phi(x)\|_{\mathfrak{G}^x, \alpha} \; \leqslant \; C_\alpha (1 + d(x, x_0))^{s_\alpha}, \quad x \in X. \tag{H1-a}
\end{equation}
Further, the sequence of exponents $\{s_\alpha\}_{\alpha \in \mathbb{N}_0}$ satisfies:
\begin{equation}\label{eq:H1-b}
\limsup_{\alpha \to \infty} (\alpha - s_\alpha) \; = \; +\infty \; . \tag{H1-b}
\end{equation}

\medskip

To formulate our second hypothesis, we first introduce local approximations of the $0$-chain $\Phi$, which will be used to construct finite-volume truncations centered at the reference point $x_0$ appearing in \textbf{(H1)}.

\noindent For each $x \in X$ and $k\in\N_0$, by Remark~\ref{Remark: approximant attained}, one can choose a self-adjoint element $\mathbb{E}_\Phi(x,k) \in \bb{A}_k^x$ such that
\begin{equation}\label{eq: minimal approximants}
    f^{\mathfrak{G}^x}(k,\Phi(x)) \; = \; \|\Phi(x) - \mathbb{E}_\Phi(x,k)\| \; .
\end{equation}
Using these local operators, we define a truncated $0$-chain $\mathbb{E}_\Phi^{[8k]}: X \rightarrow \bb{A}_\infty$ by
\begin{equation}\label{eq: 0-chain cutoff}
	\mathbb{E}_\Phi^{[8k]}(x) = 
		\begin{cases} 
			\mathbb{E}_\Phi(x, 4k) & \text{if } x \in B_{x_0}(4k), \\ 
			0 & \text{otherwise}. 
		\end{cases}
\end{equation}
By condition~\eqref{eq: compatibility 1}, for every $x \in B_{x_0}(4k)$ we have $\mathbb{E}_\Phi(x, 4k) \in \bb{A}_{4k}^x \subseteq \bb{A}_{8k}^{x_0}$. Set
$$ H^{[8k]} \; := \; \sum_{x \in X} \mathbb{E}_\Phi^{[8k]}(x) \; .$$
Observe that the sum contains only finitely many nonzero terms. Moreover, $H^{[8k]}$ is self-adjoint and belongs to the local algebra $\bb{A}_{8k}^{x_0}$. We refer to this operator as the \emph{finite-volume Hamiltonian} associated with the truncated $0$-chain. 
\noindent The corresponding derivation
$$\delta_\Phi^{[8k]}(A) \; := \; \ii[H^{[8k]}, A] $$
generates a unique norm-continuous one-parameter group of $*$-automorphisms $T_t^{[8k]}$, which leaves $\bb{A}^{x_0}_{8k}$ invariant and satisfies, for all $A \in \bb{A}$,
$$ \frac{d}{dt}T_t^{[8k]}(A) \; = \; T_t^{[8k]}(\delta_\Phi^{[8k]}(A)),  \qquad T_0^{[8k]}(A) \; = \; A \; .$$

\noindent We are now in position to state the second hypothesis.

 \smallskip

\noindent \textbf{(H2) Super-polynomial decay of the dynamical tails.} For every $\alpha \in \N_0$ and every compact interval $I \subset \R$, there exists a constant $C = C_{\alpha,I} > 0$ such that, for every $k \in \N_0$, every
$A \in \bb{A}_k^{x_0}$, and every $t \in I$,
\begin{equation}\label{eq:H2}
\sum_{x \in B_{x_0}(4k)^c} \left\| \big[\mathbb{E}_\Phi (x, \ell_x), T_{t}^{[8k]} (A)\big] \right\| \leqslant C \, \|A\| \, \frac{1}{(1 + k)^\alpha} \; , \tag{H2}
\end{equation}
with $\ell_x := \lceil d(x, x_0)/4 \rceil$.

\begin{remark}\label{Remark: finite number terms H2}
The sum on the left-hand side of~\eqref{eq:H2} contains only finitely many non-zero terms. Indeed, since $A \in \bb{A}_k^{x_0}$ and $H^{[8k]} \in \bb{A}_{8k}^{x_0}$, we have $T_{t}^{[8k]}(A) \in \bb{A}_{8k}^{x_0}$ for every $t \in \R$. By~\eqref{eq: compatibility 2}, the commutator $\big[\mathbb{E}_\Phi (x, \ell_x), T_{t}^{[8k]} (A)\big]$ is non-vanishing only for those $x$ satisfying $d(x, x_0) \leq \ell_x + 8k$. Since $\lceil y \rceil < y + 1$, the non-zero contributions to the sum are strictly restricted to the annulus 
$$4k < d(x,x_0) < \frac{4}{3} (8k + 1) \; .$$
	\hfill $\blacktriangleleft$
\end{remark}

A natural question is whether \textbf{(H2)} depends on the particular choice of the family of local operators $\{\mathbb{E}_\Phi(x,k)\}$. Since the elements satisfying \eqref{eq: minimal approximants} are not unique, this dependence is not immediately clear. The following proposition shows that \textbf{(H2)} is independent of this choice: if it holds for one such family, then it holds for any other.

\begin{proposition}\label{prop:properties_approximants}
Let $\Phi: X \to \bb{A}_\infty$ be a $0$-chain satisfying \textbf{(H1)}, and let $\{\mathbb{E}_\Phi(x, k)\}_{x \in X, k \in \mathbb{N}_0}$ be a family of self-adjoint local operators satisfying Eq.~\eqref{eq: minimal approximants}. Then the following properties hold:
\begin{enumerate}
    \item[(i)] For every $x \in X$ and $k, \alpha \in \mathbb{N}_0$,
    \begin{equation}\label{eq:prop_bound_local}
    \|\mathbb{E}_\Phi (x, k)\|_{\mathfrak{G}^x, \alpha} \; \leqslant \; 2 \|\Phi(x)\|_{\mathfrak{G}^x, \alpha} \; .
    \end{equation}
        
    \item[(ii)] For every $x \in X$ and $k, \alpha \in \mathbb{N}_0$, the truncated $0$-chain satisfies
    \begin{equation}\label{eq:prop_bound_truncated}
    \|\mathbb{E}_\Phi^{[8k]}(x)\|_{\mathfrak{G}^x, \alpha} \; \leqslant \; 2 C_\alpha \,  \chi_{B_{x_0}(4k)}(x) \, (1 + d(x,x_0))^{s_\alpha} \; \leqslant \; 2 C_\alpha (1 + 4k)^{s_\alpha} \; ,
    \end{equation}
    where $\chi_{B_{x_0}(4k)}(\cdot)$ denotes the indicator function over $B_{x_0}(4k)$.
    
    \item[(iii)] If \textbf{(H2)} holds for the family $\{\mathbb{E}_\Phi(x,k)\}$, then it also holds for any other family of self-adjoint local operators $\{\mathbb{F}_\Phi(x,k)\}$ satisfying~\eqref{eq: minimal approximants}.
\end{enumerate}
\end{proposition}
\begin{proof}
	To prove $(i)$, first observe that for every $A \in \bb{A}$, $x \in X$ and $r \in \N_0$, one has 
	$$f^{\mathfrak{G}^x}(r,A) \leqslant \|A\|.$$
	Moreover, the function $r \mapsto f^{\mathfrak{G}^x}(r,A)$ is non-increasing, i.e.,
	$$
		f^{\mathfrak{G}^x}(r_2,A) \leq f^{\mathfrak{G}^x}(r_1,A), \qquad r_2 \geq r_1.
	$$
	By the triangle inequality and the minimizing property~\eqref{eq: minimal approximants}, we obtain
	$$
		\|\mathbb{E}_\Phi(x,k)\| \, \leqslant \, \|\Phi(x)\| + \|\Phi(x) - \mathbb{E}_\Phi(x,k)\| \, = \, \|\Phi(x)\| + f^{\mathfrak{G}^x}(k, \Phi(x)) \, \leq 2 \, \|\Phi(x)\|.
	$$
	
	\noindent Now, observe that $f^{\mathfrak{G}^x}(r, \mathbb{E}_\Phi(x,k)) = 0$ for all $r \geq k$. For $r < k$, given any $B \in \bb{A}_r^x$, we have
	$$ \|\mathbb{E}_\Phi(x,k) - B\| \, \leqslant \, \|\mathbb{E}_\Phi(x,k) - \Phi(x)\| + \|\Phi(x) - B\|.$$
Taking the infimum over $B \in \bb{A}_r^x$, it follows that
	$$ f^{\mathfrak{G}^x}(r, \mathbb{E}_\Phi(x,k)) \, \leq \, f^{\mathfrak{G}^x}(k, \Phi(x)) + f^{\mathfrak{G}^x}(r, \Phi(x)) \, \leq \, 2 f^{\mathfrak{G}^x}(r, \Phi(x)),$$
	where the last inequality follows from the monotonicity of $f^{\mathfrak{G}^x}(\, \cdot \, ,\Phi(x))$. Multiplying both sides by $(1 + r)^\alpha$ and taking the supremum over all $r \in \N_0$, we conclude that
	$$\|\mathbb{E}_\Phi(x,k)\|_{\mathfrak{G}^x, \alpha} \; \leqslant \; 2 \|\Phi(x)\|_{\mathfrak{G}^x, \alpha} \; ,$$
which proves~\eqref{eq:prop_bound_local}.
	
	\medskip
	
	For $(ii)$, we apply $(i)$ together with the growth condition~\eqref{eq:H1-a}. For $x \in B_{x_0}(4k)$, one has
	$$ \|\mathbb{E}_\Phi^{[8k]}(x)\|_{\mathfrak{G}^x, \alpha} \; = \; \|\mathbb{E}_\Phi(x,4k)\|_{\mathfrak{G}^x, \alpha} \; \leqslant \; 2 \|\Phi(x)\|_{\mathfrak{G}^x, \alpha} \; \leqslant \; 2 C_\alpha (1 + d(x,x_0))^{s_\alpha} \; .$$
Since $d(x, x_0) \leqslant 4k$ on the support of $\mathbb{E}_\Phi^{[8k]}$, it follows that
$$\|\mathbb{E}_\Phi^{[8k]}(x)\|_{\mathfrak{G}^x, \alpha} \; \leqslant \; 2 C_\alpha (1 + 4k)^{s_\alpha} \; .$$	
	For $x \notin B_{x_0}(4k)$, one has $\mathbb{E}_\Phi^{[8k]}(x) = 0$, so the bound holds trivially. This proves~\eqref{eq:prop_bound_truncated}.

 \smallskip

	To prove $(iii)$, let $\{\mathbb{E}_\Phi(x,k)\}$ be a family satisfying \textbf{(H2)}, and let $\{\mathbb{F}_\Phi(x,k)\}$ be another family of self-adjoint local operators satisfying Eq.~\eqref{eq: minimal approximants}. For each $k \in \N_0$, denote by $\widetilde{H}^{[8k]}$ the finite-volume Hamiltonian constructed from the latter family, and by $N^{[8k]}$ its associated dynamics. 
	
	\noindent Fix a compact interval $I \subset \R$. For $k \in \N_0$, $A \in \bb{A}_k^{x_0}$, and $t \in I$, the triangle inequality gives
	\begin{equation}\label{eq: errors}
		\begin{aligned}
			&\sum_{x \in B_{x_0}(4k)^c} \big \|[\mathbb{F}_\Phi(x, \ell_x), N_t^{[8k]}(A)]\big\| \; \leqslant \; \sum_{x \in B_{x_0}(4k)^c} \big\|[\mathbb{E}_\Phi(x,\ell_x), T_t^{[8k]}(A)]\big\| + R_1 + R_2 \; ,
		\end{aligned}
	\end{equation}
	where
	\begin{align*}
		R_1 \; &:= \; \sum_{x \in B_{x_0}(4k)^c} \big\|[\mathbb{F}_\Phi(x, \ell_x) - \mathbb{E}_\Phi(x,\ell_x), T_t^{[8k]}(A)]\big\| \; , \\
		R_2 \; &:= \; \sum_{x \in B_{x_0}(4k)^c} \big\|[\mathbb{F}_\Phi(x,\ell_x), N_t^{[8k]}(A) - T_t^{[8k]}(A)]\big\| \; .
\end{align*}
The first term on the right-hand side of~\eqref{eq: errors} is controlled by \textbf{(H2)}. It remains to show that $R_1$ and $R_2$ decay faster than any inverse power of $k$, uniformly for $t \in I$.

\noindent Fix $\alpha \in \N_0$. By the minimizing property~\eqref{eq: minimal approximants},
\begin{equation*}
	\|\mathbb{F}_\Phi(x, \ell_x) - \mathbb{E}_\Phi(x, \ell_x)\| \; \leqslant \; 2f^{\mathfrak{G}^x}(\ell_x, \Phi(x)) \; .
\end{equation*}
Using this estimate, the norm preserving property of $T_t^{[8k]}$, and the growth condition~\eqref{eq:H1-a}, we obtain, for any $\beta \in \N_0$,
\begin{align*}
	\left\|\left[\mathbb{F}_\Phi(x, \ell_x) - \mathbb{E}_\Phi(x, \ell_x), T_t^{[8k]}(A)\right]\right\| \; &\leqslant \; 4 \|A\| f^{\mathfrak{G}^x}(\ell_x, \Phi(x)) \\
	&\leqslant \; 4 C_\beta \, \|A\| \, \frac{(1 + d(x, x_0))^{s_\beta}}{(1 + \ell_x)^\beta} \\
	&\leqslant \; 4^{\beta + 1} C_\beta \, \|A\| (1 + d(x, x_0))^{s_\beta - \beta} \; ,
\end{align*}
	where in the last inequality we use $1 + \ell_x \geq (1 + d(x, x_0))/4$. By~\eqref{eq:H1-b}, we can choose $\beta$ such that $\beta - s_\beta \geq \alpha + \mu + 2$, where $\mu$ is the exponent in the volume growth condition~\eqref{eq: Volume growth}. Hence,
	\begin{align}
		R_1 \; &\leqslant \; 4^{\beta + 1}C_\beta \, \|A\| \sum_{x \in B_{x_0}(4k)^c} \frac{1}{(1 + d(x,x_0))^{\alpha + \mu + 2}} \notag\\
		&\leqslant \; \frac{D_\alpha \, \|A\|}{(1 + 4k)^\alpha} \; ,
\label{eq01: first error}
\end{align}
where $D_\alpha > 0$. In the last inequality, we used $\sum_{x \in X} (1 + d(x, x_0))^{-\mu - 2} < \infty$.

 \smallskip

	\noindent We now estimate $R_2$. To compare the two finite-volume dynamics, consider the function
$$ g(s) \; := \; T_{t - s}^{[8k]}\big(N_{s}^{[8k]}(A)\big), \qquad s \in \R \; .$$
This function is continuously differentiable, with $g(0) = T_{t}^{[8k]}(A)$ and $g(t) = N_{t}^{[8k]}(A)$. Moreover,
$$ \frac{dg}{ds}(s) \; = \; \ii \, T_{t - s}^{[8k]}\big([\widetilde{H}^{[8k]} - H^{[8k]}, \, N_{s}^{[8k]}(A)] \big) \; . $$
Hence, 
$$ N_{t}^{[8k]}(A) - T_{t}^{[8k]}(A) \; = \; \ii \int_0^t T_{t - s}^{[8k]}\big([\widetilde{H}^{[8k]} - H^{[8k]}, \, N_{s}^{[8k]}(A)] \big) \, ds.$$
Using that both dynamics are isometries then yields
\begin{align*}
\left\|N_{t}^{[8k]}(A) - T_{t}^{[8k]}(A)\right\| \; &\leqslant \; \int_0^{|t|} 2 \, \|\widetilde{H}^{[8k]} - H^{[8k]}\| \, \|A\| \, ds \\
&\leqslant \; 2 |t| \, \|A\| \, \|\widetilde{H}^{[8k]} - H^{[8k]}\| \; .
\end{align*}

\noindent Using once more the minimizing property~\eqref{eq: minimal approximants}, together with~\eqref{eq:H1-a} and the volume growth~\eqref{eq: Volume growth}, yields, for every $\gamma \in \N_0$,
\begin{align*}
\|\widetilde{H}^{[8k]} - H^{[8k]}\| \; &\leqslant \;  2 \, \sum_{\substack{x \in X \\ d(x,x_0)\leq 4k}} f^{\mathfrak{G}^x}(4k,\Phi(x)) \\
&\leqslant \; 2 C_V \, C_\gamma (1 + 4k)^{\mu + s_\gamma - \gamma} \; .
\end{align*}
Thus,
\begin{equation}\label{eq002: estimate difference}
	\left\|N_{t}^{[8k]}(A) - T_{t}^{[8k]}(A)\right\| \; \leqslant \; 4 C_V \, C_\gamma \, |t| \, \|A\| (1 + 4k)^{\mu + s_\gamma - \gamma} \; .
\end{equation}
Since both $T_t^{[8k]}(A)$ and $N_t^{[8k]}(A)$ belong to $\bb{A}_{8k}^{x_0}$, by Remark~\ref{Remark: finite number terms H2} we have that only sites $x$ satisfying $4k < d(x, x_0) < \frac{4}{3}(8k + 1)$ can contribute to $R_2$. Furthermore, from $(i)$, the growth condition~\eqref{eq:H1-a} and the volume bound~\eqref{eq: Volume growth}, we have
$$ \sum_{\substack{x \in X \\ 4k <d(x,x_0) < \frac{4}{3}(8k + 1)}} \|\mathbb{F}_\Phi(x,\ell_x)\| \; \leqslant \; D (1 + 4k)^{s_1 + \mu} \; , $$
where $D > 0$ is independent of $k$. Combining this estimate with~\eqref{eq002: estimate difference} yields
\begin{equation*}
	R_2 \; \leqslant \; D_\gamma' \, |t| \, \|A\| (1 + 4k)^{2\mu + s_1 + s_\gamma - \gamma} \; .
\end{equation*}
By~\eqref{eq:H1-b}, we can choose $\gamma$ so that $\gamma - s_\gamma > \alpha + 2\mu + s_1$. Since $I$ is compact, there exists $D_{\alpha, I} > 0$ such that
\begin{equation}\label{eq02: second error}
	R_2 \; \leqslant \; \frac{D_{\alpha, I} \, \|A\|}{(1 + 4k)^\alpha}, \qquad t \in I \; .
\end{equation}
Therefore, combining~\eqref{eq01: first error} and~\eqref{eq02: second error}, and using \textbf{(H2)} for the family $\{\mathbb{E}_\Phi(x,k)\}$, we establish \textbf{(H2)} for $\{\mathbb{F}_\Phi(x,k)\}$.
\end{proof}

\medskip

Before stating the main result of this section, we establish a technical lemma showing that the derivations associated with the finite-volume truncations of a $0$-chain converge strongly, with respect to the Fr\'echet topology, to the full derivation.

\begin{lemma}\label{Lemma: convergence derivations}
	Let $\Phi : X \to \bb{A}_\infty$ be a $0$-chain satisfying \textbf{(H1)}. For each $k \in \N_0$, let $\mathbb{E}_\Phi^{[8k]}$ be the truncated $0$-chain defined in~\eqref{eq: 0-chain cutoff}, and denote by $\delta_\Phi^{[8k]}$ the associated derivation. Then, for every $A \in \bb{A}_\infty$, the sequence $\{\delta_\Phi^{[8k]}(A)\}_{k \in \mathbb{N}_0}$ converges to $\delta_\Phi(A)$ in the Fréchet sense. That is, for every $\alpha \in \N_0$,
$$ \|\delta_\Phi^{[8k]}(A) - \delta_\Phi(A)\|_{\mathfrak{G}^{x_0}, \alpha} \longrightarrow 0 \qquad \text{as } k \to \infty.$$
\end{lemma}
\begin{proof}
According to Proposition~\ref{prop:properties_approximants}, for every $k \in \N_0$, $x \in X$, and $\alpha \in \N_0$, one has
$$ \|\mathbb{E}_\Phi^{[8k]}(x)\|_{\mathfrak{G}^x, \alpha} \; \leqslant \; 2C_\alpha (1 + d(x,x_0))^{s_\alpha} \; . $$
Since this estimate is uniform in $k$, from Proposition~\ref{Prop: 0-chain and continuous derivation general setting} we conclude that the family of derivations $\big\{\delta_\Phi^{[8k]}\big\}_{k \in \N_0}$ is equicontinuous on $\bb{A}_\infty$. More precisely, for every $\alpha \in \N_0$, there exist constants $D_\alpha > 0$ and $\beta \in \N_0$ such that for all $A \in \bb{A}_\infty$ and $k \in \N_0$,
$$ \|\delta_\Phi^{[8k]}(A)\|_{\mathfrak{G}^{x_0}, \alpha} \; \leqslant \; D_\alpha \|A\|_{\mathfrak{G}^{x_0}, \beta} \; . $$

\noindent We begin by establishing convergence in the $C^*$-norm for local operators. Let $B \in \bb{A}_{\rm loc}$ and take $k \in \N$ sufficiently large such that $B \in \bb{A}_{k}^{x_0}$. Then
\begin{equation}\label{eq: lemma convergence derivations for N zero}
\| \delta_\Phi(B) - \delta_\Phi^{[8k]}(B)\| \; \leqslant \; \sum_{x \in B_{x_0}(4k)} \| [\Phi(x) - \mathbb{E}_\Phi^{[8k]}(x), B] \| + \sum_{x \in B_{x_0}(4k)^c}\|[\Phi(x), B] \|.
\end{equation}
For the first sum, the minimizing property~\eqref{eq: minimal approximants}, the growth condition~\eqref{eq:H1-a} and the volume bound~\eqref{eq: Volume growth} give, for every $\beta \in \N_0$,
	\begin{align}
		\sum_{x \in B_{x_0}(4k)} \| [\Phi(x) - \mathbb{E}_\Phi^{[8k]}(x), B]\| \; &\leqslant \; 2 \, \|B\| \sum_{x \in B_{x_0}(4k)} \|\Phi(x) - \mathbb{E}_\Phi^{[8k]}(x) \| \notag \\
		&\leqslant \; 2 \, \|B\| \sum_{x \in B_{x_0}(4k)} \frac{\|\Phi(x)\|_{\mathfrak{G}^x, \beta}}{(1 + 4k)^\beta}\notag \\
		 &\leqslant \; 2 \, C_V \, C_\beta \, \|B\| (1 + 4k)^{\mu + s_\beta - \beta} \label{eq00: lemma convergence derivations for N zero}\; .
	\end{align}
We now estimate the second sum in~\eqref{eq: lemma convergence derivations for N zero}. For $x \notin B_{x_0}(4k)$, we have $\ell_x < \frac{1}{4} d(x, x_0) + 1$, and hence
$$ \ell_x + k \; < \; \frac{1}{4} d(x, x_0) + k + 1 \; \leqslant \; \frac{1}{4} d(x, x_0) + 3k \; < \; d(x, x_0).$$
Thus, since $\mathbb{E}_\Phi(x, \ell_x) \in \bb{A}_{\ell_x}^{x}$, the compatibility condition~\eqref{eq: compatibility 2} gives $[\mathbb{E}_\Phi(x, \ell_x), B] = 0$. Hence, using again~\eqref{eq: minimal approximants}, \eqref{eq:H1-a} and~\eqref{eq: Volume growth}, 	
	\begin{align}
\sum_{x \in B_{x_0}(4k)^c}\|[\Phi(x),B]\| \; &= \; \sum_{x \in B_{x_0}(4k)^c} \|[\Phi(x)-\mathbb{E}_\Phi(x, \ell_x),B]\| \notag \\
&\leqslant \; 2 \, \|B\| \sum_{x \in B_{x_0}(4k)^c} f^{\mathfrak{G}^x}(\ell_x, \Phi(x)) \notag \\
&\leqslant  \; 2 \, C_\beta \, \|B\| \sum_{x \in B_{x_0}(4k)^c} \frac{(1 + d(x, x_0))^{s_\beta}}{(1 + \ell_x)^{\beta}} \notag \\
&\leqslant \; 2^{2\beta + 1} \, C_\beta \,  \|B\| \sum_{x \in B_{x_0}(4k)^c} (1 + d(x, x_0))^{s_\beta - \beta} \notag \\
&\leqslant \; \frac{2^{2\beta + 1} \, C_\beta \, \|B\|}{1 + 4k} \sum_{x \in B_{x_0}(4k)^c} (1 + d(x, x_0))^{s_\beta - \beta + 1} \label{eq01: lemma convergence derivations for N zero} \; .
\end{align}
	Combining~\eqref{eq00: lemma convergence derivations for N zero} and~\eqref{eq01: lemma convergence derivations for N zero} and choosing $\beta \in \N_0$ such that $\beta - s_\beta > \mu + 3$, we obtain
	$$\| \delta_\Phi(B) - \delta_\Phi^{[8k]}(B)\| \; \leqslant \; \frac{2 C_V \, C_\beta \|B\|}{(1 + 4k)^3} + \frac{2^{2\beta + 1} \, C_\beta \, \|B\|}{1 + 4k} \left(\sum_{x \in X} (1 + d(x, x_0))^{-\mu - 2}\right),$$
	which converges to $0$ as $k \to \infty$.

 \smallskip
	
\noindent This proves the convergence in the $C^*$-norm for elements $B \in \bb{A}_{\rm loc}$. Using the density of $\bb{A}_{\rm loc}$ in $\bb{A}_\infty$ and the equicontinuity of the family $\{\delta_\Phi^{[8k]}\}$, a standard $\varepsilon/3$ argument provides the convergence for any $B \in \bb{A}_\infty$.

 \smallskip

\noindent We now prove convergence with respect to the Fréchet topology. Fix $A \in \bb{A}_\infty$ and $\alpha \in \N_0$. For each $R \in \N_0$, let $A|_R \in \bb{A}_R^{x_0}$ be such that
$$ f^{\mathfrak{G}^{x_0}}(R, A) \; = \; \|A - A|_R\| \; . $$
Using the triangle inequality, one gets
\begin{align}
\|\delta_\Phi^{[8k]}(A) - \delta_\Phi(A)\|_{\mathfrak{G}^{x_0}, \alpha} \; &\leqslant \; \|\delta_\Phi^{[8k]}(A - A|_R) - \delta_\Phi(A - A|_R)\|_{\mathfrak{G}^{x_0}, \alpha} \notag  \\
&\quad + \|\delta_\Phi^{[8k]}(A|_R) - \delta_\Phi(A|_R)\|_{\mathfrak{G}^{x_0}, \alpha} \; .\label{eq: lemma convergence derivations for N general 2}
\end{align}

\noindent Since the family $\{\delta_\Phi^{[8k]}\}_{k \in \N_0}$ is equicontinuous and $\delta_\Phi$ is continuous, for any $\gamma \in \N_0$ there exist $D_\gamma > 0$ and $\beta(\gamma) \in \N_0$ such that
\begin{equation}\label{eq: lemma convergence for N general 1 bound}
\|\delta_\Phi^{[8k]}(B) - \delta_\Phi(B)\|_{\mathfrak{G}^{x_0}, \gamma} \; \leqslant \; D_\gamma \, \|B\|_{\mathfrak{G}^{x_0}, \beta(\gamma)}, \qquad \forall\, B \in \bb{A}_\infty, \; \forall \, k \in \N_0.
\end{equation}

\noindent Applying~\eqref{eq: lemma convergence for N general 1 bound} with $B = A - A|_R$ and $\gamma = \alpha$, we obtain
\begin{equation*}
\|\delta_\Phi^{[8k]}(A - A|_R) - \delta_\Phi(A - A|_R)\|_{\mathfrak{G}^{x_0}, \alpha} \; \leqslant \; D_\alpha \, \|A - A|_R\|_{\mathfrak{G}^{x_0}, \beta(\alpha)} \; .
\end{equation*}

\noindent Let $\varepsilon > 0$. Since $A \in \bb{A}_\infty$, we can choose $R$ sufficiently large so that
\begin{equation}\label{eq: lemma convergence derivations first term epsilon}
D_\alpha \, \|A - A|_R\|_{\mathfrak{G}^{x_0}, \beta(\alpha)} \; < \; \frac{\varepsilon}{3}.
\end{equation}

\noindent Fix such an $R$ and set
$$ \Delta_k \; := \; \delta_\Phi^{[8k]}(A|_R) - \delta_\Phi(A|_R) \; .$$

\noindent We now estimate $\|\Delta_k\|_{\mathfrak{G}^{x_0}, \alpha}$. Let $\rho \in \N_0$. If $r \leqslant \rho$, then
\begin{equation*}
(1 + r)^\alpha f^{\mathfrak{G}^{x_0}}(r, \Delta_k) \; \leqslant \; (1 + \rho)^\alpha \|\Delta_k\| \; .
\end{equation*}

\noindent On the other hand, if $r > \rho$, then
\begin{align*}
(1 + r)^\alpha f^{\mathfrak{G}^{x_0}}(r, \Delta_k) \; &= \; \frac{(1 + r)^\alpha}{(1 + r)^{\alpha + 1}} (1 + r)^{\alpha + 1} f^{\mathfrak{G}^{x_0}}(r, \Delta_k) \nonumber \\
&\leqslant \; \frac{1}{(1 + \rho)} \|\Delta_k\|_{\mathfrak{G}^{x_0}, \alpha + 1} \nonumber \\
&\leqslant \; D_{\alpha + 1} \, \|A|_R\|_{\mathfrak{G}^{x_0}, \beta(\alpha + 1)} \frac{1}{(1 + \rho)} \; , 
\end{align*}
where in the last inequality we used~\eqref{eq: lemma convergence for N general 1 bound} with $\gamma = \alpha + 1$.

 \smallskip

\noindent Hence, choose $\rho$ sufficiently large so that
\begin{equation}\label{eq1: lemma convergence Delta}
	D_{\alpha + 1} \, \|A|_R\|_{\mathfrak{G}^{x_0}, \beta(\alpha + 1)} \frac{1}{(1 + \rho)} < \frac{\varepsilon}{3} \; .
\end{equation}
For such a fixed $\rho$, since $\|\Delta_k\| \to 0$ as $k \to \infty$ by the first part of the proof, there exists $K \in \N_0$ such that for every $k \geqslant K$,
\begin{equation}\label{eq2: lemma convergence Delta}
	(1 + \rho)^\alpha \|\Delta_k\| \; < \; \frac{\varepsilon}{3} \; . 
\end{equation}

\noindent Combining~\eqref{eq1: lemma convergence Delta} and~\eqref{eq2: lemma convergence Delta}, we obtain, for every $k \geqslant K$,
\begin{align*}
\|\Delta_k\|_{\mathfrak{G}^{x_0}, \alpha} \; &= \; \|\Delta_k\| + \sup_{r \in \N_0}(1 + r)^\alpha f^{\mathfrak{G}^{x_0}}(r,\Delta_k)\\
&\leqslant \; \|\Delta_k\| + \max \left\{(1 + \rho)^\alpha \|\Delta_k\|, \, D_{\alpha + 1} \, \|A|_R\|_{\mathfrak{G}^{x_0}, \beta(\alpha + 1)}\frac{1}{(1 + \rho)}\right\}\\
&< \; \frac{2}{3}\varepsilon \; .
\end{align*}

\noindent Thus, combining this estimate with~\eqref{eq: lemma convergence derivations first term epsilon} and~\eqref{eq: lemma convergence derivations for N general 2} yields
$$\|\delta_\Phi^{[8k]}(A) - \delta_\Phi(A)\|_{\mathfrak{G}^{x_0}, \alpha} \; < \; \varepsilon, $$
for all sufficiently large $k$. Therefore, $\delta_\Phi^{[8k]}(A) \to \delta_\Phi(A)$ in the Fréchet topology, which concludes the proof.
\end{proof}

We now state the main result of this section. The strategy of its proof follows that developed in~\cite[Theorem~7]{Teufel-Generated-Spatially-Growing}, where a stronger assumption than \textbf{(H2)} is imposed in the context of quantum spin algebras.

\begin{theorem}\label{thm:integration_derivation}
Let $\Phi:X\to\bb{A}_\infty$ be a $0$-chain satisfying \textbf{(H1)} and \textbf{(H2)}. Then the associated derivation $\delta_\Phi$ generates a unique Fréchet-strongly continuous one-parameter group of automorphisms $T:\R \to \operatorname{Aut}(\bb{A}_\infty)$.

\noindent Moreover, each $T_t$ is the restriction of a $*$-automorphism of $\bb{A}$, and these extensions form a strongly continuous one-parameter group with respect to the $C^*$-norm topology. This group is the unique strongly continuous one-parameter group of $*$-automorphisms of $\bb{A}$ whose generator extends $\delta_\Phi$.
\end{theorem}

\begin{proof}
	We first construct the dynamics on the $C^*$-algebra $\bb{A}$ and then study its restriction to the Fréchet $*$-algebra $\bb{A}_\infty$.

\medskip

\noindent \textbf{Step 1: Construction of the dynamics on $\bb{A}$.}

\medskip

Fix a compact interval $I \subset \R$ containing $0$, and denote its length by $|I|$. We first show that, for each $A \in \bb{A}$, the sequence $\{T_t^{[8k]}(A)\}_{k \in \N_0} \subset \bb{A}$ is Cauchy in norm, uniformly for $t \in I$. 

\noindent Let $k \geqslant l$. Choose $A|_l \in \bb{A}_{l}^{x_0}$ such that $f^{\mathfrak{G}^{x_0}}(l, A) = \|A -A|_l\|$. By the triangle inequality, we obtain
\begin{align}
\|T_t^{[8k]}(A) - T_t^{[8l]}(A) \|  \; &\leqslant\; \|T_t^{[8k]}(A - A|_l) - T_t^{[8l]}(A - A|_l) \| \notag \\
&+ \|T_t^{[8k]}(A|_l) - T_{t}^{[8l]}(A|_l)\| \; .\label{eq1: Proof Integrating derivation}
\end{align}
Since both $T_t^{[8k]}$ and $T_t^{[8l]}$ are norm-preserving, one obtains, for the first term at the right-hand side, 
\begin{equation}\label{eq2: Proof Integrating derivation}
\|T_t^{[8k]}(A - A|_l) - T_t^{[8l]}(A - A|_l) \| \; \leqslant \; 2 \, f^{\mathfrak{G}^{x_0}}(l,A) \; .
\end{equation}
To estimate the second term on the right-hand side of Eq.~\eqref{eq1: Proof Integrating derivation}, consider the function
$$ g(s) \; := \; T_{t - s}^{[8k]} \bigl(T_{s}^{[8l]}(A|_l) \bigr) \; . $$
The function $g$ is continuously differentiable, with
$$\frac{dg}{ds}(s) \; = \; \ii \, T_{t - s}^{[8k]}\Bigl([H^{[8l]} - H^{[8k]}, T_{s}^{[8l]}(A|_l)]\Bigr) \; .$$
Since $g(0) = T_t^{[8k]}(A|_l)$ and $g(t) = T_t^{[8l]}(A|_l)$, setting $J_t = [\min \{0, t\}, \max \{0, t\}]$, we obtain
\begin{align}
\|T_t^{[8k]}(A|_l) - T_{t}^{[8l]}(A|_l)\| \; &\leqslant \; \int_{J_t} ds \, \bigl\|[H^{[8l]} - H^{[8k]}, T_{s}^{[8l]}(A|_l)] \bigr\| \nonumber\\
&\leqslant \; \sum_{x \in B_{x_0}(4k)} \int_{J_t} ds \, \bigl\|[\mathbb{E}_\Phi^{[8k]}(x) - \mathbb{E}_\Phi^{[8l]}(x), T_{s}^{[8l]}(A|_l)]\bigr\|  \notag \\
&\leqslant \; R_A + R_B + R_C \; , \label{eq3: Proof Integrating derivation}
\end{align}
where
\begin{align*}
R_A \; &:= \; \sum_{x \in B_{x_0}(4l)} \int_{J_t} ds \, \| [\mathbb{E}_\Phi (x, 4k) - \mathbb{E}_\Phi(x, 4l), T_{s}^{[8l]}(A|_l)] \| \; , \\
R_B \; &:= \; \sum_{x \in B_{x_0}(4k) \setminus B_{x_0}(4l)} \int_{J_t} ds \, \| [\mathbb{E}_\Phi (x, 4k) - \mathbb{E}_\Phi(x, \ell_x), T_{s}^{[8l]}(A|_l)]\| \; , \\
R_C \; &:= \; \sum_{x \in B_{x_0}(4k) \setminus B_{x_0}(4l)} \int_{J_t} ds \, \| [\mathbb{E}_\Phi(x, \ell_x), T_{s}^{[8l]}(A|_l)]\| \; . 
\end{align*}

\noindent We estimate the three terms $R_A$, $R_B$ and $R_C$ separately. Using the minimizing property~\eqref{eq: minimal approximants}, the growth condition~\eqref{eq:H1-a}, the volume bound~\eqref{eq: Volume growth} and $\|A|_l\| \leq 2\|A\|$, we obtain, for any $\beta \in \N_0$,
\begin{align*}
	R_A \; &\leqslant \; 8 \, |t| \, \|A\| \sum_{x \in B_{x_0}(4l)} f^{\mathfrak{G}^{x}}(4l, \Phi(x)) \\
			&\leqslant \; 8 \, C_V \; C_\beta |I| \, \|A\| \, (1 + 4l)^{\mu + s_\beta - \beta} \; .
\end{align*} 
By~\eqref{eq:H1-b}, one may choose $\beta$ sufficiently large such that $\beta - s_\beta > \alpha + \mu$ for any prescribed $\alpha \in \N_0$. Thus, 
\begin{equation}\label{eq: Bound RA proof integrating derivaation}
	R_A \; \leqslant \; 8 \, C_V \; C_\beta |I| \, \|A\| \, (1 + 4l)^{-\alpha} \; .
\end{equation}

\noindent For $R_B$, the minimizing property~\eqref{eq: minimal approximants} and $\ell_x \leq 4k$ on $B_{x_0}(4k)$ imply 
$$R_B \; \leqslant \; 8 \, |t| \, \|A\| \sum_{x \in B_{x_0}(4l)^c} f^{\mathfrak{G}^{x}}(\ell_x, \Phi(x)) \; .$$
Since $1 + \ell_x \geq 1 + d(x, x_0)/4$, \eqref{eq:H1-a} gives, for any $\beta \in \N_0$:
$$R_B \; \leqslant \; 4^{2 + \beta} \, C_\beta \, |I| \, \|A\| \sum_{x \in B_{x_0}(4l)^c} (1 + d(x, x_0))^{s_\beta - \beta} \; .$$
As before, by~\eqref{eq:H1-b}, we can choose $\beta$ such that $\beta - s_\beta > \mu + 2 + \alpha$. With such a choice, we obtain
\begin{equation}\label{eq: Bound RB proof integrating derivaation}
	R_B \; \leqslant \; 4^{2 + \beta} \, C_\beta \left(\sum_{x \in X} (1 + d(x, x_0))^{-\mu - 2}\right) |I| \, \|A\| (1 + 4l)^{-\alpha} \; .
\end{equation}
For $R_C$, since $A|_l \in \bb{A}_{l}^{x_0}$ and $J_t \subseteq I$, we can apply~\eqref{eq:H2} to the dynamics $T_s^{[8l]}$. Hence, we obtain
\begin{equation}\label{eq: Bound RC proof integrating derivaation}
	R_C \; \leqslant \; 2^{2\alpha + 1} C_{\alpha,I} \, |I| \, \|A\| (1 + 4l)^{-\alpha} \; .
\end{equation}
Combining~\eqref{eq1: Proof Integrating derivation},~\eqref{eq2: Proof Integrating derivation},~\eqref{eq3: Proof Integrating derivation},~\eqref{eq: Bound RA proof integrating derivaation},~\eqref{eq: Bound RB proof integrating derivaation}, and~\eqref{eq: Bound RC proof integrating derivaation}, we obtain, for every $\alpha \in \N_0$, uniformly for $t \in I$ and $k \geq l$,
\begin{equation}\label{eq0: Limit bound norm case}
	\|T_t^{[8k]}(A) - T_t^{[8l]}(A)\| \; \leqslant \; 2f^{\mathfrak{G}^{x_0}}(l, A) + D_{\alpha, I} \, |I| \, \|A\| \, \frac{1}{(1 + 4l)^{\alpha}} \; ,
\end{equation}
where $D_{\alpha, I} > 0$ depends only on $\alpha$ and $I$. Since $f^{\mathfrak{G}^{x_0}}(l, A) \to 0$ as $l \to \infty$, we conclude that the sequence $\{T_t^{[8k]}(A)\}_{k \in \N_0}$ is Cauchy in norm, uniformly on compact time intervals. We therefore define
$$T_t(A) \; := \; \lim_{k \to \infty} T_t^{[8k]}(A) \; .$$
As a pointwise norm limit of $*$-automorphisms, each $T_t$ is an isometric $*$-endomorphism of $\bb{A}$. Passing to the limit in~\eqref{eq0: Limit bound norm case} and using the definition of the spatial norms yields, for $A \in \bb{A}_\infty$, $t \in I$, and $\alpha \in \N_0$,
\begin{equation}\label{eq1: Limit bound norm case}
\|T_t(A) - T_t^{[8k]}(A)\| \; \leqslant \; E_{\alpha, I} \frac{\|A\|_{\mathfrak{G}^{x_0}, \alpha}}{(1 + 4k)^\alpha} \; ,
\end{equation}
with $E_{\alpha, I} > 0$ depending only on $\alpha$ and $I$.
	\medskip
	
	\noindent\textit{One-parameter group property.}

 \smallskip
		
	\noindent To establish the group property on $T$, fix $A \in \bb{A}$ and $s, t \in \R$. Since $T_t^{[8k]}$ is norm preserving, we have
	\begin{align*}
	\|T_t^{[8k]}(T_s^{[8k]}(A)) &- T_t(T_s(A))\| \\ &\leqslant \; \|T_t^{[8k]}(T_s^{[8k]}(A)) - T_t^{[8k]}(T_s(A))\| + \|T_t^{[8k]}(T_s(A)) - T_t(T_s(A))\| \\
	&= \; \|T_s^{[8k]}(A) - T_s(A)\| + \|T_t^{[8k]}(T_s(A)) - T_t(T_s(A))\| \; .
	\end{align*}
	Both terms in the last line tend to $0$ as $k \to \infty$. Since, for each $k$, $T^{[8k]}$ is a strongly continuous one-parameter group of $*$-automorphisms, one has, for all $A \in \bb{A}$ and $t, s \in \R$, $T_{t + s}^{[8k]}(A) = T_t^{[8k]} \circ T_s^{[8k]}(A)$. Thus, $T_t \circ T_s = T_{s + t}$. Since, moreover, $T_0 = \operatorname{Id}$, each $T_t$ is invertible with inverse $T_{-t}$, and hence a $*$-automorphism of $\bb{A}$.
	
	\medskip
	
	\noindent\textit{Strong continuity.}

 \smallskip
	
	\noindent Fix $A \in \bb{A}$. We show that the map $t \mapsto T_t(A)$ is continuous in the $C^*$-norm topology. Let $t \in \R$ and $\varepsilon > 0$. Fix a compact interval $I$ containing $t$ and $0$. For $s \in I$ and $k \in \N$,
	\begin{align*}
		\|T_t(A) - T_s(A)\| \; &\leqslant \; \|T_t(A) - T_{t}^{[8k]}(A)\| \\
&\quad + \|T_{t}^{[8k]}(A) - T_{s}^{[8k]}(A)\| \\
&\quad + \|T_{s}^{[8k]}(A) - T_s(A)\| \; .
\end{align*}
Choose $k$ large enough so that the first and third terms are bounded by $\varepsilon/3$. Since each $T^{[8k]}$ is strongly continuous, there exists $\eta > 0$ such that for $|t - s| < \eta$, the middle term is bounded by $\varepsilon/3$. This proves strong continuity.
	
	\medskip
	
	\noindent \textit{Differential equation in the $C^*$-norm.}

 \smallskip
	
	\noindent For $A \in \bb{A}_\infty$, the finite-volume dynamics satisfy	
	$$T_{t + h}^{[8k]}(A) - T_{t}^{[8k]}(A) \; = \;  \, \int_{t}^{t + h} T_{s}^{[8k]}(\delta_\Phi^{[8k]}(A)) \, ds ,$$
	where the integral is understood in the $C^*$-norm sense. Fix a compact interval $I$ such that $t, t + h \in I$. Since the convergence of $T_t^{[8k]}(A)$ is uniform on compact intervals, the left-hand side above converges to $ T_{t + h}(A) - T_t(A)$. On the other hand, for the right-hand side, consider the estimation
	\begin{align*}
	\|T_s(\delta_\Phi(A)) - T_{s}^{[8k]}(\delta_\Phi^{[8k]}(A))\| \; &\leqslant \; \|T_s(\delta_\Phi(A)) - T_s^{[8k]}(\delta_\Phi(A))\| \\
	 &+ \|T_s^{[8k]}(\delta_\Phi(A)) - T_{s}^{[8k]}(\delta_\Phi^{[8k]}(A))\| \; .
	\end{align*}
	The first term converges to $0$, uniformly for $s \in I$, by construction. Since $T_t^{[8k]}$ is norm preserving, then, by Lemma~\ref{Lemma: convergence derivations}, the second term converges to $0$. Hence,
	$$T_{t + h}(A) - T_t(A) \; = \; \int_t^{t + h} T_s(\delta_\Phi(A)) \, ds \; .$$	
	Since the map $ s \mapsto T_s(A)$ is strongly continuous, it follows that 
	$$\frac{d}{dt}T_t(A) \; = \; T_t(\delta_\Phi(A)) \; ,$$
	where the derivative is understood in the $C^*$-norm topology.
	
	\medskip
	
	\noindent \textit{Uniqueness}

 \smallskip
	
	\noindent To conclude the discussion for the $C^*$-norm topology, it remains to show that $T_t$ is unique. Let $N_t$ be any strongly continuous one-parameter group of $*$-automorphisms of $\bb{A}$ whose infinitesimal generator extends $\delta_\Phi$. Let us show that the sequence $\{T^{[8k]}_t(A)\}_{k \in \N_0}$ also converges to $N_t(A)$ for all $A \in \bb{A}$.
	
	\medskip
	
	\noindent Fix $A \in \bb{A}$ and $t  \in \R$. Let $I \subset \R$ be a compact interval containing $t$ and $0$, and set $J_t = [\min\{0, t\}, \max\{0, t\}]$. For each $k \in \N_0$, consider the function
	 $$g(s) \; = \; N_{t - s}(T_s^{[8k]}(A|_k)) \; .$$
	Since the curve $s \mapsto T_s^{[8k]}(A|_k)$ is continuously differentiable and takes values in $\bb{A}_{8k}^{x_0}\subset\bb{A}_\infty$, and since the generator of $N$ extends $\delta_\Phi$, the function $g$ is continuously differentiable, with
	$$\frac{dg}{ds}(s) \; = \; N_{t - s} \big((\delta_\Phi^{[8k]} - \delta_\Phi)(T_s^{[8k]}(A|_k))\big) \; .$$
	Moreover, $g(0) = N_t(A|_k)$ and $g(t) = T_t^{[8k]}(A|_k)$. Therefore, we have
	\begin{align*}
	\|N_t(A) - T_{t}^{[8k]}(A)\| \; &\leqslant \; \|N_t(A - A|_k) - T_{t}^{[8k]}(A - A|_k)\| + \|N_t(A|_k) - T_{t}^{[8k]}(A|_k)\| \\
	&\leqslant 2f^{\mathfrak{G}^{x_0}}(k, A) + \sum_{x \in X} \int_{J_t} ds \, \| [\Phi(x) - \mathbb{E}_\Phi^{[8k]}(x), T_{s}^{[8k]}(A|_k)]\| \\
	&\leqslant 2f^{\mathfrak{G}^{x_0}}(k, A) \\
	& + \; \sum_{x \in B_{x_0}(4k)} \int_{J_t} ds \, \|[\Phi(x) - \mathbb{E}_\Phi(x, 4k), T_{s}^{[8k]}(A|_k)]\| \\
		& + \; \sum_{x \in B_{x_0}(4k)^c} \int_{J_t} ds \, \|[\Phi(x) - \mathbb{E}_\Phi(x, \ell_x), T_{s}^{[8k]}(A|_k)]\| \\
		& + \; \sum_{x \in B_{x_0}(4k)^c} \int_{J_t} ds \, \|[\mathbb{E}_\Phi(x, \ell_x), T_{s}^{[8k]}(A|_k)]\| \; .
\end{align*}
	The last three terms are estimated exactly as in the bounds for~\eqref{eq: Bound RA proof integrating derivaation},~\eqref{eq: Bound RB proof integrating derivaation}, and~\eqref{eq: Bound RC proof integrating derivaation}. Each of them tends to $0$ as $k \to \infty$. Consequently, $N_t (A)$ is the limit of $T_{t}^{[8k]}(A)$, which proves the uniqueness of the limit dynamics.
	
	\medskip
	
	\noindent \textbf{Step 2: The dynamics on $\bb{A}_\infty$.}
	
	\medskip
	
	We now show that $T_t$ leaves $\bb{A}_\infty$ invariant and satisfies the conditions of Definition~\ref{Definition: One Parameter Frechet}. 	
	
	\medskip
	
	\noindent \textit{Fréchet continuity}

 \smallskip
	
	\noindent Fix a compact interval $I \subset \R$ containing $0$, $A \in \bb{A}_\infty$ and $\alpha \in \N_0$. As in Step~1, for each $k \in \N_0$ let $A|_k \in \bb{A}^{x_0}_k$ be such that $f^{\mathfrak{G}^{x_0}}(k, A) = \|A - A|_k\|$. For any $k \in \N_0$ and $t \in I$, observe that $T_t^{[8k]}(A|_k)$ belongs to $\bb{A}_{8k}^{x_0}$. Using the triangle inequality, that $f^{\mathfrak{G}^{x_0}}(8k, T_t^{[8k]}(A|_k)) = 0$ and~\eqref{eq1: Limit bound norm case}, one obtains, for any $\beta \in \N_0$,
\begin{align}
	f^{\mathfrak{G}^{x_0}}(8k, T_t(A)) \; &\leqslant \; f^{\mathfrak{G}^{x_0}}(8k, T_t(A) - T_t^{[8k]}(A)) + f^{\mathfrak{G}^{x_0}}(8k, T_t^{[8k]}(A) - T_t^{[8k]}(A|_k)) \notag \\
	&\leqslant \; \|T_t(A) - T_t^{[8k]}(A)\| + \|A - A|_k\| \notag \\
	&\leqslant \; E_{\beta, I} \frac{\|A\|_{\mathfrak{G}^{x_0}, \beta}}{(1 + 4k)^\beta} + f^{\mathfrak{G}^{x_0}}(k, A) \; . \label{eq: Intermediate bound Frechet continuity}
\end{align}	
	Using the monotonicity of $r \mapsto f^{\mathfrak{G}^{x_0}}(r, T_t(A))$ and~\eqref{eq: Intermediate bound Frechet continuity} with $\beta = \alpha$, we obtain
\begin{align*}
	\sup_{r \in \N_0}(1 + r)^\alpha f^{\mathfrak{G}^{x_0}}(r, T_t(A)) \; &= \; \sup_{k \in \N_0}\left(\max_{r \in \{8k, \ldots, 8k + 7\}}(1 + r)^\alpha f^{\mathfrak{G}^{x_0}}(r, T_t(A))\right) \\
	&\leqslant \; \sup_{k \in \N_0} (8 + 8k)^\alpha f^{\mathfrak{G}^{x_0}}(8k, T_t(A)) \\
	&\leqslant \; 8^\alpha\left(1 + E_{\alpha, I}\right) \|A\|_{\mathfrak{G}^{x_0}, \alpha} \; .
\end{align*}
Consequently, since $\|T_t(A)\| = \|A\|$,
\begin{equation}\label{eq: Frechet continuity}
	\|T_t(A)\|_{\mathfrak{G}^{x_0}, \alpha} \; \leqslant \; K_{\alpha, I} \, \|A\|_{\mathfrak{G}^{x_0}, \alpha} \; , \qquad K_{\alpha,I} \; := \; 1 + 8^\alpha(1 + E_{\alpha,I}) \; .
\end{equation}
In particular, $T_t$ maps $\bb{A}_\infty$ continuously into itself. Applying the same argument to $T_{-t}$ shows that $T_t$ is a Fréchet-continuous automorphism.
	
\medskip

\noindent \textit{Strong continuity in the Fréchet topology.}

 \smallskip

\noindent Fix $A \in \bb{A}_\infty$. Let $t_0 \in \R$ and let $I = [-|t_0| - 1, |t_0| + 1] \subset \R$. Hence, given $h \in \R$ with $|h| < 1$, from~\eqref{eq: Frechet continuity} and the one-parameter group condition, one has, for every $\alpha \in \N_0$,
	$$\|T_{t_0 + h}(A) - T_{t_0}(A)\|_{\mathfrak{G}^{x_0}, \alpha} \; = \; \|T_{t_0}(T_h(A) - A)\|_{\mathfrak{G}^{x_0}, \alpha} \; \leqslant \; K_{\alpha, I} \, \|T_h(A) - A\|_{\mathfrak{G}^{x_0}, \alpha} \; ,$$
	with $K_{\alpha, I}$ as in~\eqref{eq: Frechet continuity}. Therefore, it is enough to show the continuity at $t_0 = 0$.

 \smallskip
	
	\noindent Recall the definition of the norms $\|\cdot\|_{\mathfrak{G}^{x_0}, \alpha}$,
	$$ \|T_h (A) - A\|_{\mathfrak{G}^{x_0}, \alpha} \; = \;  \|T_h(A) - A\| + \sup_{r \in \N_0}(1 + r)^\alpha f^{\mathfrak{G}^{x_0}}(r, T_h(A) - A) \; .$$
	Since $T$ is strongly continuous with respect to the $C^*$-norm, the first term converges to $0$ as $h \to 0$. For the second term, fix $R \in \N_0$, and let $\beta > \alpha$. If $r \geq R$, then
	\begin{align*}
		(1 + r)^\alpha f^{\mathfrak{G}^{x_0}}(r, T_h(A) - A) \; &= \; \frac{1}{(1 + r)^{\beta - \alpha}}(1 + r)^\beta f^{\mathfrak{G}^{x_0}}(r, T_h(A) - A)\\
		&\leqslant \; \frac{1}{(1 + R)^{\beta - \alpha}} (1 + K_{\beta, I})\|A\|_{\mathfrak{G}^{x_0}, \beta} \; ,
	\end{align*}	 
		where in the last inequality we have used~\eqref{eq: Frechet continuity}. On the other hand, if $r < R$, then
	$$(1 + r)^\alpha f^{\mathfrak{G}^{x_0}}(r, T_h(A) - A) \; \leqslant \; (1 + R)^\alpha \|T_h(A) - A\| \; .$$
	Consequently, given $\varepsilon > 0$, one can choose $R$ sufficiently large such that
	$$\frac{1}{(1 + R)^{\beta - \alpha}} (1 + K_{\beta, I})\|A\|_{\mathfrak{G}^{x_0}, \beta}  \; < \; \frac{\varepsilon}{3} \; ,$$
	and then choose $\eta > 0$ such that, whenever $|h| < \eta$,
	$$(1 + R)^\alpha \|T_h(A) - A\| \; < \; \frac{\varepsilon}{3} \; .$$
	Hence, it follows that
	$$\|T_h(A) - A\|_{\mathfrak{G}^{x_0}, \alpha} \; < \; \varepsilon \; .$$
	
	\noindent \textit{Differential equation in the Fréchet topology.}

 \smallskip
	
	\noindent We now show that $T$ solves the differential equation
	$$\frac{d}{dt}T_t(A) \; = \; T_t (\delta_\Phi(A)),\qquad A \in \bb{A}_\infty \; ,$$	
	 where the derivative is understood in the Fréchet topology.

 \smallskip
	 
	 \noindent Fix $A \in \bb{A}_\infty$ and $\alpha \in \N_0$. Consider the function
	 $$F: \R \rightarrow \bb{A}_\infty, \qquad F(t) := T_t(\delta_\Phi(A)) \; .$$
	Since $\delta_\Phi(A) \in \bb{A}_\infty$, and $T$ is strongly continuous in the Fréchet topology, it follows that $F$ is continuous. According to \cite[Theorem 3.27]{RudinFunctional}, the integral
	$$\int_{t}^{t + h} F(s) \, ds = \int_{t}^{t + h} T_s(\delta_\Phi(A)) \, ds$$
	exists in the Fréchet sense. Since $\|\cdot\|_{\mathfrak{G}^{x_0}, 0}$ is equivalent to $\|\cdot\|$, this integral agrees with the one obtained in the $C^*$-norm topology, and, therefore,
	\begin{equation}\label{eq0: diff equation frechet}
		T_{t + h} (A) - T_t (A) \; = \; \int_{t}^{t + h} T_s(\delta_\Phi(A)) \, ds \; .
	\end{equation}
	Let $\tau := |t| + 1$ and $|h| < 1$, and restrict $F$ to the compact interval $[-\tau, \tau]$. Since $F$ is continuous, there exists a constant $C_{\tau, A, \alpha} > 0$ such that
	$$\|T_s (\delta_\Phi(A))\|_{\mathfrak{G}^{x_0}, \alpha} \; \leqslant \; C_{\tau, A, \alpha}, \qquad s \in [-\tau, \tau] \; .$$
	Hence,
	\begin{equation}\label{eq1: diff equation frechet}
		\left\| \int_{t}^{t + h} T_s (\delta_\Phi(A)) \, ds \right\|_{\mathfrak{G}^{x_0}, \alpha} \; \leqslant \; \int_{\min \{t, t + h\}}^{\max \{t, t + h\}} ds \, \|T_s (\delta_\Phi(A))\|_{\mathfrak{G}^{x_0}, \alpha} \; \leqslant \;  |h| C_{\tau, A, \alpha} \; .
	\end{equation}
	Combining~\eqref{eq0: diff equation frechet} and~\eqref{eq1: diff equation frechet}, one obtains
	\begin{equation}\label{eq2: diff equation frechet}
		\left\|\frac{T_{t + h} (A) - T_t (A)}{h}\right\|_{\mathfrak{G}^{x_0}, \alpha} \; \leqslant \; C_{\tau, A, \alpha} \; . 
	\end{equation}
	Set
	$$D_h \; := \; \frac{T_{t + h} (A) - T_t (A)}{h} - T_t (\delta_\Phi(A)) \; .$$
	From estimate~\eqref{eq2: diff equation frechet}, it follows that the family $\{\|D_h\|_{\mathfrak{G}^{x_0}, \alpha}\}_{|h| < 1}$ is uniformly bounded. Moreover, from the differential equation in the $C^*$-norm topology, one already has that $\|D_h\| \to 0$ as $h \to 0$. To see that $D_h \to 0$ with respect to $\|\cdot\|_{\mathfrak{G}^{x_0}, \alpha}$, take $\beta > \alpha$. For every $R \in \N_0$ and $r \geq R$, one has 
	$$(1 + r)^\alpha f^{\mathfrak{G}^{x_0}}(r, D_h) \; \leqslant \; \frac{1}{(1 + r)^{\beta - \alpha}}(1 + r)^{\beta} f^{\mathfrak{G}^{x_0}}(r, D_h) \; \leqslant \; \frac{1}{(1 + R)^{\beta - \alpha}}\|D_h\|_{\mathfrak{G}^{x_0}, \beta} \; .$$
	Since $\|D_h\|_{\mathfrak{G}^{x_0}, \beta}$ is uniformly bounded in $h$, the right-hand side above can be made arbitrarily small by taking $R$ sufficiently large, uniformly in $h$. On the other hand, for $r < R$,	
	$$(1 + r)^\alpha f^{\mathfrak{G}^{x_0}}(r, D_h) \; \leqslant \; (1 + R)^\alpha \|D_h\| \; ,$$
	which converges to $0$ as $h \to 0$. Therefore, 
	$$\|D_h\|_{\mathfrak{G}^{x_0}, \alpha} \to 0 \text{  as  } h \to 0,$$
	for every $\alpha \in \N_0$. This proves the desired property.

\smallskip

\noindent \textit{Uniqueness.}

 \smallskip

\noindent Finally, let $S$ be another Fréchet-strongly continuous one-parameter group of automorphisms of $\bb{A}_\infty$ generated by $\delta_\Phi$. As in the proof of \cite[Proposition~5.2]{PartI}, the group $S$ extends to a strongly continuous one-parameter group of $*$-automorphisms of $\bb{A}$ whose generator extends $\delta_\Phi$. By the uniqueness established in Step 1, this extension coincides with $T$ on $\bb{A}$, and hence $S_t = T_t|_{\bb{A}_\infty}$ for all $t\in\R$.
\end{proof}

\begin{remark}\label{Remark: core infinitesimal generator}
Let $\Delta$ denote the infinitesimal generator of the strongly continuous one-parameter group of $*$-automorphisms of $\bb{A}$ extending the dynamics $T$ obtained in Theorem~\ref{thm:integration_derivation}. By the differential equation established in Step 1 of its proof, we have
$$
\bb{A}_\infty\subseteq D(\Delta), \qquad \Delta|_{\bb{A}_\infty} \; = \; \delta_\Phi \; .
$$
Since $\bb{A}_\infty$ is norm-dense in $\bb{A}$ and invariant under the dynamics (Step 2 of the proof), it follows from \cite[Corollary~3.1.7]{Bratteli-Robinson-1} that $\bb{A}_\infty$ is a core for $\Delta$. Consequently, $\overline{\delta_\Phi} = \Delta$, where the closure is taken in the $C^*$-norm topology.
\hfill $\blacktriangleleft$
\end{remark}

\subsection{Examples of dynamical generation in quantum spin algebras}

We conclude this section with two examples of $0$-chains in quantum spin algebras satisfying the hypotheses of Theorem~\ref{thm:integration_derivation}. The first concerns uniform $0$-chains whose associated dynamics satisfy Lieb--Robinson estimates (for a comprehensive treatment of Lieb--Robinson bounds, see~\cite{Nachtergaele-Sims-Young-Quasilocality-bounds}). The second is based on the construction in \cite[Examples III.1 and III.5]{JulianLiebRobinson} of a Fréchet-continuous automorphism that does not satisfy the Lieb--Robinson condition.

\begin{example}

	Consider the spin algebra $\bb{A}$ over the lattice $\Z^n$, endowed with the $\|\cdot\|_\infty$-metric inherited from $\R^n$, and let $\bb{A}_\infty$ denote the corresponding Fréchet $*$-algebra of almost-local observables.

 \smallskip

\noindent Let $\Phi : \Z^n \to \bb{A}_\infty$ be a \emph{uniform $0$-chain}, \ie, for every $\alpha \in \N_0$ there exists a constant $C_\alpha > 0$ such that
$$ \sup_{x \in \Z^n} \|\Phi(x)\|_{\mathfrak{G}^x, \alpha} \; \leqslant \; C_\alpha \; . $$
The uniformity of $\Phi$ immediately implies Hypotheses~\eqref{eq:H1-a} and~\eqref{eq:H1-b}. Moreover, by Proposition~\ref{prop:properties_approximants}, the family of truncated $0$-chains $\{\mathbb{E}_\Phi^{[8k]}\}_{k\in\N_0}$ satisfies
\begin{equation}\label{eq: uniform bound truncated 0 chains}
	 \sup_{k \in \N_0} \sup_{x \in \Z^n} \|\mathbb{E}_\Phi^{[8k]}(x)\|_{\mathfrak{G}^x, \alpha} \; \leqslant \; 2 \, C_\alpha \; .
\end{equation}
Following the construction in \cite[Appendix E]{Kapustin-Sopenko-Local-Noether}, we associate local interactions $\check{\Phi}$ and $\check{\mathbb{E}}_\Phi^{[8k]}$ with $\Phi$ and $\mathbb{E}_\Phi^{[8k]}$, respectively. By the uniform bound~\eqref{eq: uniform bound truncated 0 chains}, one can choose a common, rapidly decaying and monotonically decreasing function $F_\Phi$ such that
\begin{align*}
    \sup_{x \in \Z^n}\sum_{\substack{Z \subset \Z^n, \, |Z| < \infty \\ Z \ni x}} \frac{\|\check{\Phi}(Z)\|}{F_\Phi(1 + \operatorname{diam}(Z))} \; &< \;  \infty \; ,\\
   \sup_{k \in \N_0} \sup_{x \in \Z^n}\sum_{\substack{Z \subset \Z^n, \, |Z| < \infty \\ Z \ni x}} \frac{\|\check{\mathbb{E}}_\Phi^{[8k]}(Z)\|}{F_\Phi(1 + \operatorname{diam}(Z))} \; &< \;  \infty \; .
\end{align*}
Consequently, the Lieb--Robinson bounds (see~\cite{Nachtergaele-Sims-Young-Quasilocality-bounds}) ensure that, for every compact interval $I \subset \R$, there exists a constant $C_I > 0$ such that 
\begin{equation*}
    \|[T_t^{[8k]}(A),B]\| \leqslant C_I \, \|A\| \, \|B\| \sum_{p \in \Sigma_1} \sum_{q \in \Sigma_2} F_\Phi(d(p, q)) \; ,
\end{equation*}
for all $k \in \N_0$, $t \in I$, and all local observables $A$ and $B$ with disjoint supports $\Sigma_1$ and $\Sigma_2$, respectively.

 \smallskip

\noindent We now use this estimate to verify Hypothesis~\eqref{eq:H2}. Fix $x_0 \in \Z^n$ and a compact interval $I \subset \R$, and recall that
$$ \ell_x := \left\lceil \frac{d(x,x_0)}{4} \right\rceil \; . $$
By Remark~\ref{Remark: finite number terms H2}, the sum appearing in~\eqref{eq:H2} contains only finitely many nonzero terms, corresponding to sites $x \in \Z^n$ satisfying
$$ 4k < d(x,x_0) < \frac{4}{3}(8k+1). $$

\noindent Let $k \geq 1$ and $A \in \bb{A}^{x_0}_k$. By Proposition~\ref{prop:properties_approximants} and the uniformity of $\Phi$, we have $\|\mathbb{E}_\Phi(x, \ell_x)\| \leqslant 2C_0$. Moreover, for every $p \in B_{x_0}(k)$ and $q \in B_x(\ell_x)$, the triangle inequality gives
\begin{align*}
d(p,q) \; &\geqslant \; d(x,x_0) - d(x,q) - d(p,x_0) \\
&\geqslant \; d(x, x_0)- \ell_x -k \\
&\geqslant \; \frac{3}{4} d(x,x_0)- k -1.
\end{align*}
Since $\mathbb{E}_\Phi(x,\ell_x)\in \bb{A}_{\ell_x}^x$ and $F_\Phi$ is non-increasing, the Lieb--Robinson estimate yields, for every $t \in I$,
\begin{align*}
\bigl\| [\mathbb{E}_\Phi(x, \ell_x), T_t^{[8k]}(A)] \bigr\| \; &\leqslant  \; 2 \, C_0 \, C_I \,\|A\| \sum_{p \in B_{x_0}(k)} \sum_{q \in B_x(\ell_x)} F_\Phi(d(p,q)) \\
&\leqslant \; 2 \, C_0 \, C_I \,\|A\| \, |B_{x_0}(k)| \, |B_x(\ell_x)| \, F_\Phi(2k - 1) \; .
\end{align*}
On the annulus under consideration, we have
$$ \ell_x \; < \; \frac{8k + 1}{3} + 1 \; .$$
Thus, by the polynomial volume growth of $\Z^n$, there exists a constant $D_I > 0$, independent of $x$, $k$, and $t \in I$, such that
$$\big\|[\mathbb{E}_\Phi(x, \ell_x), T_t^{[8k]}(A)]\big\| \; \leqslant \; D_I(1 + k)^{2n} \|A\| F_\Phi(2k - 1) \; .$$
Using once more the volume growth condition to bound the number of sites in the annulus, we obtain 
\begin{equation*}
\sum_{x \in B_{x_0}(4k)^c} \big\|[\mathbb{E}_\Phi(x, \ell_x), T_t^{[8k]}(A)]\big\| \; \leqslant \; D'_I (1 + k)^{3n}\|A\| F_\Phi(2k - 1) \; ,
\end{equation*}
where $D'_I > 0$ is independent of $k$, $A$, and $t$. Since $F_\Phi$ is rapidly decaying, the right-hand side decays faster than any polynomial. Therefore, Hypothesis~\eqref{eq:H2} follows for $k \geq 1$. For $k = 0$ the resulting sum contains finitely many terms, each bounded by $4C_0\|A\|$, so that~\eqref{eq:H2} holds after enlarging the constant.

\hfill $\blacktriangleleft$
\end{example}
\begin{remark}
As shown in~\cite{Nachtergaele-Sims-Young-Quasilocality-bounds}, the uniform Lieb--Robinson estimates allow one to construct the infinite-volume dynamics $T_t$ as the $C^*$-norm limit of certain family of finite-volume dynamics,  and, furthermore, the resulting limit dynamics satisfies the same type of Lieb--Robinson bounds (see, for instance, \cite[Theorem 3.5 and Corollary 3.6]{Nachtergaele-Sims-Young-Quasilocality-bounds}). In~\cite{JulianLiebRobinson}, it was shown that automorphisms satisfying such bounds are also Fréchet-continuous on $\bb{A}_\infty$.

\hfill $\blacktriangleleft$
\end{remark}

\begin{example}
	
Let $\zeta:\Z \to \Z$ be a strictly increasing function such that, for some $q \geq 2$, there exist constants $c, C > 0$ satisfying
$$ c (1 + |n|)^q \; \leqslant \; 1 + |\zeta(n)| \; \leqslant \; C(1 + |n|)^q$$
and
$$0 \; < \; \Delta_\zeta(n) \; := \; \zeta(n + 1) - \zeta(n) \; \leqslant \; C(1 + |n|)^{q - 1}, $$
for all $n \in \Z$. Let $\bb{A}$ be the spin-chain algebra of quasi-local observables over the lattice $\Z$, with $\bb{A}(\{x\}) \cong \operatorname{Mat}_p(\C)$ for all $x \in \Z$ and some fixed $p \in \N$, and let $\bb{A}_\infty$ denote the corresponding Fréchet $*$-algebra of almost-local observables. As shown in~\cite[Examples III.1 and III.5]{JulianLiebRobinson}, the function $\zeta$ defines an automorphism $T_\zeta$ on $\bb{A}$ that exchanges observables at the sites $\zeta(n)$ and $\zeta(n+1)-1$. 

\noindent For each $n \in \Z$, let $I_n \; := \; [\zeta(n),\zeta(n + 1) - 1] \cap \Z$. Since the local algebra $\bb{A}(I_n)$ is a finite-dimensional matrix algebra and $T_\zeta^2 = \operatorname{Id}$, the restriction of $T_\zeta$ to $\bb{A}(I_n)$ is implemented by a self-adjoint unitary $U_n \in \bb{A}(I_n)$, namely,
$$ \operatorname{Ad}_{U_n} \; = \; T_\zeta|_{\bb{A}(I_n)} \; .$$
Setting $H_n \; := \; \frac{\pi}{2}(\mathbf{1} - U_n),$ we have $U_n = \expo{\ii H_n}$ and $\|H_n\| \leq \pi$. We define the $0$-chain $\Phi: \Z \rightarrow \bb{A}_\infty$ by 
$$ \Phi(x) \; = \; \begin{cases}
H_n & \text{if } x = \zeta(n),\\
0 & \text{otherwise}.
\end{cases}
$$
We first verify Hypotheses~\eqref{eq:H1-a} and~\eqref{eq:H1-b}. Since $H_n$ is supported in $I_n$ and $\operatorname{diam}(I_n) = \Delta_\zeta(n) - 1$, for every $\alpha \in \N_0$ we obtain
\begin{align*}
\|\Phi(\zeta(n))\|_{\mathfrak{G}^{\zeta(n)}, \alpha} \; &= \; \|H_n\| + \sup_{r \in \N_0} (1 + r)^\alpha \inf_{B \in \bb{A}(B_{\zeta(n)}(r))}\|H_n - B\|\\
&\leqslant \; \pi + \pi \, (1 + \Delta_\zeta(n))^\alpha \; .
\end{align*}

\noindent By the growth assumptions on $\zeta$ and $\Delta_\zeta$, there exists a constant $D_\zeta > 0$ such that
$$\Delta_\zeta (n) \; \leqslant \; D_\zeta (1 + |\zeta(n)|)^{\frac{q - 1}{q}} \; , \qquad \text{for all }n \in \Z \; .$$
	Thus, there exists a constant $C_{\alpha, \zeta} > 0$ such that 
	$$\|\Phi(\zeta(n))\|_{\mathfrak{G}^{\zeta(n)}, \alpha} \; \leqslant \; C_{\alpha, \zeta} (1 + |\zeta(n)|)^{\frac{q - 1}{q} \ \alpha} \; .$$
	Since $\Phi(x) = 0$ for $x \notin \{\zeta(n): \, n \in \Z\}$, Hypothesis~\eqref{eq:H1-a} follows with $x_0 = 0$ and $s_\alpha = \frac{q - 1}{q} \alpha$. Moreover, $\alpha - s_\alpha = \frac{\alpha}{q}$, which tends to $\infty$ as $\alpha \to \infty$. Hence, Hypothesis~\eqref{eq:H1-b} follows.

 \smallskip

\noindent We now verify Hypothesis~\eqref{eq:H2}. Observe that the intervals $I_n$ are pairwise disjoint, and so
$$ [H_n, H_m] = 0, \qquad n \neq m. $$
Moreover, we may choose the self-adjoint minimizing operators $\mathbb{E}_\Phi(\zeta(n), r)$ to be supported in $I_n \cap B_{\zeta(n)}(r)$. Indeed, applying the normalized partial trace over the sites outside $I_n$ to any self-adjoint minimizer in $\bb{A}(B_{\zeta(n)}(r))$ generates another self-adjoint minimizing operator with this support property, since the corresponding partial trace is norm-contractive and leaves $H_n$ invariant. Thus, we may assume that 
$$\mathbb{E}_\Phi(\zeta(n), r) \in \bb{A}(I_n \cap B_{\zeta(n)}(r)) \; .$$ 

\noindent Fix $k \in \N$ and $A \in \bb{A}_k^0$. Recall that the truncated Hamiltonian is given by
$$H^{[8k]} \; = \; \sum_{y \in B_0(4k)} \mathbb{E}_\Phi(y, 4k) \; .$$
Since $\Phi$ vanishes outside $\{\zeta(n): n \in \Z\}$, each nonzero term in this sum is supported in an interval $I_n$ with $\zeta(n) \in B_0(4k)$. By the same reasoning, for any $x \in B_0(4k)^c$, the operator $\mathbb{E}_\Phi(x,\ell_x)$ is either zero or supported in an interval distinct from all those appearing in the truncated Hamiltonian. Since the intervals $I_n$ are pairwise disjoint, we conclude that
$$[H^{[8k]}, \mathbb{E}_\Phi(x,\ell_x)] \; = \; 0 \; .$$
Consequently,
\begin{equation*}
	[\mathbb{E}_\Phi(x,\ell_x), T_t^{[8k]}(A)] \; = \; T_t^{[8k]}([\mathbb{E}_\Phi(x,\ell_x), A]) \; .
\end{equation*}
Now, observe that the commutator $[\mathbb{E}_\Phi(x,\ell_x), A]$ vanishes. Indeed, since $x \notin B_{0}(4k)$, we have
$$|x| - \ell_x \; \geqslant \; \frac{3}{4}|x| - 1 \; > \; 3k - 1 \; \geqslant \; k \; ,$$
and therefore the balls $B_0(k)$ and $B_x(\ell_x)$ are disjoint. As $\mathbb{E}_\Phi(x,\ell_x)\in \bb{A}_{\ell_x}^x$ and $A \in \bb{A}_k^0$, we conclude that $[\mathbb{E}_\Phi(x,\ell_x), A] = 0$.

 \smallskip

\noindent In particular,
$$ \sum_{x \in B_0(4k)^c} \bigl\|[\mathbb{E}_\Phi(x, \ell_x), T_t^{[8k]}(A)]\bigr\| \; = \; 0 $$
for all $k \in \N$ and $t \in \R$. For $k = 0$, by Remark~\ref{Remark: finite number terms H2} only the sites $x = \pm 1$ can contribute, and each term is bounded by $2\pi\|A\|$. Hence, Hypothesis~\eqref{eq:H2} is satisfied (after enlarging the constant for $k = 0$).

\hfill $\blacktriangleleft$
\end{example}

\begin{remark}
\noindent For each $t \in \R$, define, on the local algebra $\bb{A}_{\rm loc}$,
$$ S_t(A) \; := \; \left(\prod_{n\in\Z}\Ad_{e^{itH_n}}\right) (A) \; .$$
Since the $H_n$'s have pairwise disjoint supports, only finitely many factors act non-trivially. Hence, it defines a one-parameter group of $*$-automorphisms of $\bb{A}_{\rm loc}$, which extends to a strongly continuous one-parameter group of $*$-automorphisms of $\bb{A}$. Let $\delta_S$ denote its infinitesimal generator. By construction,
$$ \delta_S(A) \; = \; \delta_\Phi(A),  \qquad A \in \bb{A}_{\rm loc} \; .$$
Moreover, since $\bb{A}_{\rm loc}$ is dense in $\bb{A}$ and invariant under $S_t$, it is a core for $\delta_S$.  Recalling that the $C^*$-norm is equivalent to $\|\cdot\|_{\mathfrak{G}^0, 0}$, the Fréchet continuity of $\delta_\Phi$ and the Fréchet density of $\bb{A}_{\rm loc}$ in $\bb{A}_\infty$ yield
$$
    \delta_S \; = \; \overline{\delta_\Phi|_{\bb{A}_{\rm loc}}} \; = \; \overline{\delta_\Phi} \; .
    $$
Hence, by uniqueness, $S_t = T_t$ for all $t \in \R$. In particular, since $e^{iH_n} = U_n$, we conclude that $T_1 = S_1 = T_\zeta$.

\hfill $\blacktriangleleft$
\end{remark}

\newpage

\renewcommand{\refname}{References}


\end{document}